\documentclass[11pt]{amsart}
\usepackage[OT1]{fontenc}

\usepackage[a4paper,margin=1in]{geometry}
\usepackage{amssymb,mathtools,booktabs}
\usepackage{microtype}
\usepackage{needspace}
\usepackage{tikz}
\usepackage[hidelinks]{hyperref}
\hypersetup{
  pdfauthor={Jiming Ma and Fangting Zheng},
  pdftitle={Infinitely many quasi-isometry classes of Kleinian groups with Menger limit sets}
}

\makeatletter
\renewcommand{\l@section}{\@tocline{1}{2pt}{1pc}{}{\bfseries}}
\renewcommand{\l@subsection}{\@tocline{2}{0pt}{2.8pc}{}{}}
\makeatother

\numberwithin{equation}{section}

\newtheorem{theorem}{Theorem}[section]
\newtheorem{proposition}[theorem]{Proposition}
\newtheorem{lemma}[theorem]{Lemma}
\newtheorem*{keylemma}{Key Lemma}
\newcommand{\KeyLemma}{\hyperref[lem:sectors]{Key~Lemma}}
\newtheorem{corollary}[theorem]{Corollary}

\theoremstyle{remark}
\newtheorem{remark}[theorem]{Remark}

\newcommand{\HH}{\mathbb H}
\newcommand{\RR}{\mathbb R}
\newcommand{\QQ}{\mathbb Q}
\newcommand{\ZZ}{\mathbb Z}

\newcommand{\SSS}{\mathbb S}
\newcommand{\Isom}{\operatorname{Isom}}
\newcommand{\Lk}{\operatorname{Lk}}
\newcommand{\Fix}{\operatorname{Fix}}
\newcommand{\Hull}{\operatorname{Hull}}
\newcommand{\pv}[2]{\langle #1,#2\rangle}
\newcommand{\obs}{\varphi}
\newcommand{\Ad}{\operatorname{Ad}}
\newcommand{\tr}{\operatorname{tr}}
\newcommand{\matrices}{https://github.com/GeoTopChristy/3Menger/blob/0fd0b5d9abea4862459e2b6b88e5b38fb5e57be4}
\title[Kleinian groups with Menger limit sets]{Infinitely many quasi-isometry classes of high-dimensional Kleinian groups with Menger limit sets}

\author[Jiming Ma]{Jiming Ma}
\address{School of Mathematical Sciences, Fudan University, Shanghai, China}
\email{majiming@fudan.edu.cn}

\author[Fangting Zheng]{Fangting Zheng}
\address{Department of Mathematical Sciences, Xi'an Jiaotong-Liverpool University, Suzhou, China}
\email{fangting.zheng@xjtlu.edu.cn}

\date{December 21, 2026}
\thanks{Jiming Ma was supported by NSFC No. 12671086. Fangting Zheng was supported by NSFC No. 12471067.}

\begin{document}

\begin{abstract}
We show that the universal Menger compacta \(\mu^3\) and \(\mu^2\) occur as limit sets of infinitely many pairwise non-quasi-isometric convex cocompact subgroups of \(\Isom(\HH^9)\) and \(\Isom(\HH^7)\), respectively.
\end{abstract}
\maketitle


\section{Introduction}

A fundamental problem in hyperbolic geometry is to determine which compact metrizable spaces occur as limit sets of convex cocompact discrete subgroups of \(\Isom(\HH^N)\), and to find the least possible \(N\) for a given topological type. Recall that a nonelementary discrete subgroup \(\Gamma<\Isom(\HH^N)\) is \emph{convex cocompact} if it acts cocompactly on the closed convex hull of its limit set
\[
 \Lambda_{\HH^N}(\Gamma)\subset\partial_\infty\HH^N\cong\SSS^{N-1}.
\]
Such a group is Gromov hyperbolic, and its Gromov boundary \(\partial\Gamma\) is equivariantly homeomorphic to \(\Lambda_{\HH^N}(\Gamma)\).

Classical examples of limit sets include Cantor sets, round spheres and Sierpi\'nski carpets. Let \(G\) be a hyperbolic group with one-dimensional boundary. If \(G\) does not split over a finite or virtually cyclic subgroup, then \(\partial G\) is homeomorphic to a circle, a Sierpi\'nski carpet or the Menger curve \(\mu^1\), by Theorem~4 of Kapovich and Kleiner \cite{KK}. Bourdon \cite{Bourdon} constructed convex cocompact representations of certain graph products associated to right-angled polygons in \(\HH^2\). Their limit sets are homeomorphic to \(\mu^1\) by the Main Theorem of Dymara and Osajda \cite{DO}.

In this paper we consider the universal Menger compacta \(\mu^2\) and \(\mu^3\). By universality, \(\mu^k\) contains the \(k\)-skeleton of a \((2k+2)\)-simplex. By the van Kampen--Flores theorem \cite[Theorem~5.1.1]{Matousek}, this skeleton does not embed in \(\RR^{2k}\). For \(k\ge1\) an embedding in \(\SSS^{2k}\) would miss a point by dimension and hence give an embedding in \(\RR^{2k}\). Thus if \(\mu^k\) occurs as a limit set in \(\partial_\infty\HH^N\), then \(N\ge 2k+2\). 

The first author \cite{Ma} realized \(\mu^2\) as the limit set of a convex cocompact group in \(\Isom(\HH^{10})\). The group in \cite{Ma} is associated to the compact regular right-angled dodecahedron in \(\HH^3\). This dodecahedron occurs as a facet of the regular right-angled \(120\)-cell in \(\HH^4\). We use the \(120\)-cell to realize \(\mu^3\) in \(\partial_\infty\HH^9\) and one of its facets to realize \(\mu^2\) in \(\partial_\infty\HH^7\). For other two- and three-dimensional limit sets, see Douba, Lee, Marquis and Ruffoni \cite{DLMR,DLMR3} and Ma, Yoon and Zheng \cite{MYZ}.

A related question is how many quasi-isometry classes of hyperbolic groups have a given boundary. Consider Bourdon's buildings \(I_{m,q}\) with regular right-angled \(m\)-gons as chambers and \(q\) chambers at each edge, where \(m\ge5\) and \(q\ge3\). Their boundaries are all homeomorphic to \(\mu^1\). Bourdon \cite{BourdonGAFA} computed their conformal dimension, a quasi-isometry invariant introduced by Pansu \cite{Pansu}. For fixed \(q\) it decreases strictly with \(m\). Thus even for \(q=3\) the uniform lattices in these buildings give infinitely many quasi-isometry classes.

Bourdon and Pajot \cite{BP99} proved Poincar\'e inequalities on \(\partial I_{m,q}\). Xie \cite[Theorem~1.1]{Xie} showed that any quasi-isometry between Fuchsian buildings admitting cocompact lattices is at a bounded distance from an isomorphism. For a nonelementary hyperbolic group, Bourdon and Pajot \cite{BP03} identified first \(\ell^p\)-cohomology with a Besov space on the boundary. In higher degrees Bourdon \cite[Theorem~A]{Bourdon16} gave a vanishing criterion in terms of conformal dimension.

Cashen, Dani, Schreve and Stark \cite[Theorem~5.1]{CDSS} used conformal dimension to distinguish infinitely many quasi-isometry classes of right-angled Coxeter groups with Pontryagin sphere boundary. For \(\mu^2\) and \(\mu^3\) one can fix the right-angled dodecahedron or the \(120\)-cell as chamber and vary the number \(q\ge3\) of chambers at each panel. By Dymara and Osajda \cite{DO} the boundary is homeomorphic to \(\mu^2\) or \(\mu^3\), respectively, for every \(q\). By Theorem~3.1 of Clais \cite{Clais} its conformal dimension tends to infinity with \(q\).

Here we keep three chambers at each panel and vary the chamber. In each dimension we obtain infinitely many pairwise non-quasi-isometric convex cocompact groups in the same real hyperbolic space. To distinguish the groups we use the critical exponent for top-dimensional \(\ell^p\)-homology computed in Theorem~3.7 of L\'opez Neumann \cite{LN}. See Section~\ref{sec:lp}.

Let \(Q\) be a compact right-angled hyperbolic polytope and let \(W_Q\) be the Coxeter group generated by the reflections in its facets. We associate to \(Q\) a second group by changing the order of each generator from two to three. Let \(L(Q)\) be the nerve of the facets of \(Q\). Its simplices are the collections of facets with nonempty intersection. For a finite simplicial complex \(L\), denote by \(G(L)\) the graph product of copies of \(C_3\) over the one-skeleton of \(L\). Thus
\[
G(L(Q))=\bigl\langle\, s_F \ \bigm|\
s_F^3=1,\ [s_F,s_{F'}]=1\text{ whenever } F\cap F'\ne\varnothing\,\bigr\rangle .
\]

Let \(P_4\subset\HH^4\) be the compact regular right-angled \(120\)-cell. Each of its facets is isometric to the compact regular right-angled dodecahedron \(P_3\subset\HH^3\). Mark two disjoint facets of \(P_4\). Reflect \(P_4\) in one of them and then reflect each successive copy in its remaining marked facet. Let \(Q_{4,n}\) be the union of the first \(n\) copies, with \(Q_{4,1}=P_4\). See Figure~\ref{fig:chain}.

Similarly, let \(Q_{3,n}\) be a chain of \(n\) copies of \(P_3\) joined along opposite pentagonal faces. For \(d=3,4\), put
\[
 \Gamma_{d,n}=G(L(Q_{d,n})),\qquad W_{d,n}=W_{Q_{d,n}} .
\]

The following theorem holds for any choice of the two disjoint facets of \(P_4\).

\begin{theorem}\label{thm:nine}
For every positive integer \(n\), the group \(\Gamma_{4,n}\) admits a discrete, faithful, convex cocompact representation into \(\Isom(\HH^9)\) whose limit set is homeomorphic to \(\mu^3\). Moreover, as abstract groups, the groups \(\Gamma_{4,1},\Gamma_{4,2},\ldots\) are pairwise non-quasi-isometric.
\end{theorem}

For a facet \(F\) of \(Q_{4,n}\), let \(\Delta_F<\Gamma_{4,n}\) be the subgroup generated by the \(s_{F'}\) for which \(F'\ne F\) and \(F'\cap F\ne\varnothing\). When \(n=1\), these generators correspond to the twelve pentagonal faces of \(F\). Let \(\rho_{4,n}\) be a representation as in Theorem~\ref{thm:nine}. Since \(\Delta_F\) centralizes \(s_F\), it acts on \(\Fix(\rho_{4,n}(s_F))\). Restricting to this fixed point set gives our second result.

\begin{theorem}\label{thm:seven}
For every positive integer \(n\), the group \(\Gamma_{3,n}\) admits a discrete, faithful, convex cocompact representation into \(\Isom(\HH^7)\) whose limit set is homeomorphic to \(\mu^2\). The groups \(\Gamma_{3,1},\Gamma_{3,2},\ldots\) are pairwise non-quasi-isometric.

More precisely, the two marked facets of \(P_4\) can be chosen to cut out opposite pentagons of a third facet \(F\). For every \(n\ge1\), the \(n\) copies of \(F\) then form a single facet \(F^{(n)}\) of \(Q_{4,n}\) isometric to \(Q_{3,n}\).

The representations \(\rho_{4,n}\) in Theorem~\ref{thm:nine} can be chosen so that \(\Fix(\rho_{4,n}(s_{F^{(n)}}))=M\) for all \(n\), where \(M\) is a totally geodesic copy of \(\HH^7\) in \(\HH^9\). The action of \(\Delta_{F^{(n)}}\cong\Gamma_{3,n}\) on \(M\) gives the above representation of \(\Gamma_{3,n}\), and
\[
 \Lambda_M(\Gamma_{3,n})=\Lambda_{\HH^9}(\Gamma_{4,n})
               \cap\partial_\infty M\cong\mu^2.
\]
\end{theorem}

For \(n=1\), the group \(\Gamma_{3,1}\) is precisely the group \(G_3\) of Definition~2.1 in \cite{Ma}. Thus Theorem~\ref{thm:seven} realizes the same group in \(\Isom(\HH^7)\). By Proposition~\ref{prop:sharp}, seven is the least possible dimension for a discrete faithful representation of this group. Corollary~\ref{cor:torsion-free} gives torsion-free examples in infinitely many commensurability classes in both dimensions.

In Section~\ref{sec:lobell} we give a second construction in \(\HH^7\) using a L\"obell polyhedron. For each of the three families of representations constructed here, no finite-index subgroup of the image is conjugate into an arithmetic lattice in the ambient isometry group. We prove this by computing adjoint traces in Sections~\ref{sec:trace-nine} and~\ref{sec:trace-seven}.

\subsection*{Outline of the proofs}
We first construct \(120\) rotations of order three in \(\HH^9\), one for each facet of \(P_4\). The Galois conjugate of the Gram matrix of the facet normals is realized by unit vectors in \(\RR^5\). Each normal and the corresponding unit vector span a plane of rotation.

Let \(T_F\) be the rotation corresponding to a facet \(F\). The twelve rotations associated to the facets adjacent to \(F\) preserve \(\Fix(T_F)\cong\HH^7\). Choosing the marked facets as in Theorem~\ref{thm:seven}, we add one dodecahedron to \(F\) for each new \(120\)-cell. The equality of limit sets follows by considering the centralizer of \(T_F\).

The groups \(\Gamma_{d,n}\) act geometrically on right-angled buildings with chamber \(Q_{d,n}\). Their boundaries are homeomorphic to \(\mu^{d-1}\) by Dymara and Osajda \cite{DO}. For fixed \(d\), each \(Q_{d,n}\) consists of \(n\) chambers of \(W_{d,1}\), so \([W_{d,1}:W_{d,n}]=n\). We show that the growth rates of \(W_{d,n}\) with respect to the facet reflections increase strictly with \(n\). By a theorem of L\'opez Neumann \cite{LN}, these rates distinguish the groups \(\Gamma_{d,n}\) up to quasi-isometry.

\section{Rotation sectors in the hyperboloid model}\label{sec:sectors}

\subsection{The hyperbolic space}

We equip \(V=\RR^{N,1}\) with a Lorentzian form \(\pv{\cdot}{\cdot}\) of signature \((N,1)\). In the hyperboloid model, \emph{real hyperbolic \(N\)-space} is
\[
\HH^N=\{x\in V:\pv{x}{x}=-1,\ x_{N+1}>0\}.
\]
Here the last coordinate is the time coordinate. In the matrix formulas below we shall specify the time coordinate in each basis. Thus \(\HH^N\) is the future sheet of the two-sheeted hyperboloid of unit timelike vectors in \(V\).
The \emph{visual boundary} \(\partial_\infty\HH^N\) is the set of future null rays in \(V\). We also denote
\[
\overline{\HH^N}
=\HH^N\cup\partial_\infty\HH^N.
\]
For a unit spacelike vector \(m\in V\), so that \(\pv{m}{m}=1\), the set
\[
\{x\in\HH^N:\pv{x}{m}\le 0\}
\]
is the closed half-space of \(\HH^N\) with outward normal \(m\). Its boundary
\[
\{x\in\HH^N:\pv{x}{m}=0\}
\]
is a totally geodesic hyperplane. In the Klein model, the same half-space together with its ideal boundary is described by
\[
\bigl\{[v]\in\overline{\HH^N}:\pv{v}{m}\le 0\bigr\}.
\]
This condition is independent of the choice of the future nonspacelike representative \(v\) of \([v]\), since replacing \(v\) by \(\lambda v\) with \(\lambda>0\) does not change the sign of \(\pv{v}{m}\).

\subsection{Rotations of order three}
We shall use the following result to construct the representations in Theorems~\ref{thm:nine} and~\ref{thm:seven}.

\begin{keylemma}\phantomsection\label{lem:sectors}
Let \(L\) be a finite graph and let \(N\ge 2\).
For every vertex \(i\) of \(L\), let \(s_i\) denote the corresponding
standard generator of \(G(L)\), and let \(v_i,w_i\in V\) be an
orthonormal spacelike pair. Define
\[
 E_i=\operatorname{Span}(v_i,w_i),\qquad
 m_i^\pm=\frac{\sqrt3}{2}v_i\pm\frac12 w_i .
\]
Assume the following three conditions.
\begin{enumerate}
\renewcommand{\labelenumi}{\alph{enumi}).}

\item If vertices \(i,j\) of \(L\) are adjacent, then
\[
 E_i\perp E_j.
\]

\item If vertices \(i,j\) of \(L\) are distinct and nonadjacent, then
\begin{equation}\label{eq:strict}
 \pv{m_i^\epsilon}{m_j^\eta}<-1,
\end{equation}
for every choice of signs \(\epsilon,\eta\in\{+,-\}\).

\item There exists \(o\in\HH^N\) such that for every vertex \(i\) of \(L\),
\[
 \pv{o}{w_i}=0,\qquad \pv{o}{v_i}<0.
\]

\end{enumerate}

For every vertex \(i\) of \(L\), let \(T_i\in\Isom(\HH^N)\) be the
isometry that rotates through \(-2\pi/3\) in the ordered basis
\(v_i,w_i\) of \(E_i\) and acts as the identity on \(E_i^\perp\).
Then there exists a unique group homomorphism
\[
 \rho:G(L)\longrightarrow \Isom(\HH^N)
\]
such that \(\rho(s_i)=T_i\) for every vertex \(i\) of \(L\). This
representation is discrete and faithful. If \(G(L)\) is not virtually
cyclic, then \(\rho\) is convex cocompact.
\end{keylemma}

\begin{proof}
We use column vectors. With respect to the ordered basis \(v_i,w_i\), we have
\[
 T_i|_{E_i}=\frac12\begin{pmatrix}-1&\sqrt3\\-\sqrt3&-1\end{pmatrix}.
\]
In particular,
\[
 T_iv_i=-\tfrac12v_i-\tfrac{\sqrt3}{2}w_i,\qquad
 T_iw_i=\tfrac{\sqrt3}{2}v_i-\tfrac12w_i .
\]
Thus \(T_i\) rotates clockwise through \(2\pi/3\), whereas \(T_i^{-1}\) rotates counterclockwise through \(2\pi/3\). The map \(T_i\) fixes pointwise the totally geodesic subspace \(E_i^\perp\cap\HH^N\). Clearly \(T_i^3=I\). If \(i,j\) are adjacent, \(E_i\perp E_j\) and hence \(T_iT_j=T_jT_i\). This gives the homomorphism \(\rho\).

Let \(P\) be the intersection of the closed half-spaces with outward unit normals \(m_i^\pm\), and let \(\overline P\) be its closure in the closed Klein ball. By the third assumption \(o\) is an interior point of \(P\). Let \(R_u\) be the reflection about \(u^\perp\) for a unit spacelike vector \(u\). A direct calculation gives
\[
 T_i m_i^-=-m_i^+,\qquad
 T_i=R_{m_i^-}R_{m_i^+}=R_{m_i^+}R_{w_i}=R_{w_i}R_{m_i^-}.
\]
Since \(R_{w_i}o=o\), putting \(t_i=-\pv{o}{v_i}>0\), we have
\[
 \begin{aligned}
 T_i o-o&=R_{m_i^+}o-o=-2\pv{o}{m_i^+}m_i^+=\sqrt3\,t_i m_i^+,\\
 T_i^{-1}o-o&=R_{m_i^-}o-o=-2\pv{o}{m_i^-}m_i^-=\sqrt3\,t_i m_i^- .
 \end{aligned}
\]
For \(x,y\in\HH^N\) we have \(\cosh d(x,y)=-\pv{x}{y}\). It follows that
\[
 d(x,o)\le d(x,T_i^{\pm1}o)
 \ \Longleftrightarrow\ \pv{x}{T_i^{\pm1}o-o}\le0
 \ \Longleftrightarrow\ \pv{x}{m_i^\pm}\le0.
\]
Thus the two walls of type \(i\) are the perpendicular bisectors of \([o,T_i^{\pm1}o]\). Denote their intersections with \(\overline P\) by \(\mathcal B_i^\pm\).

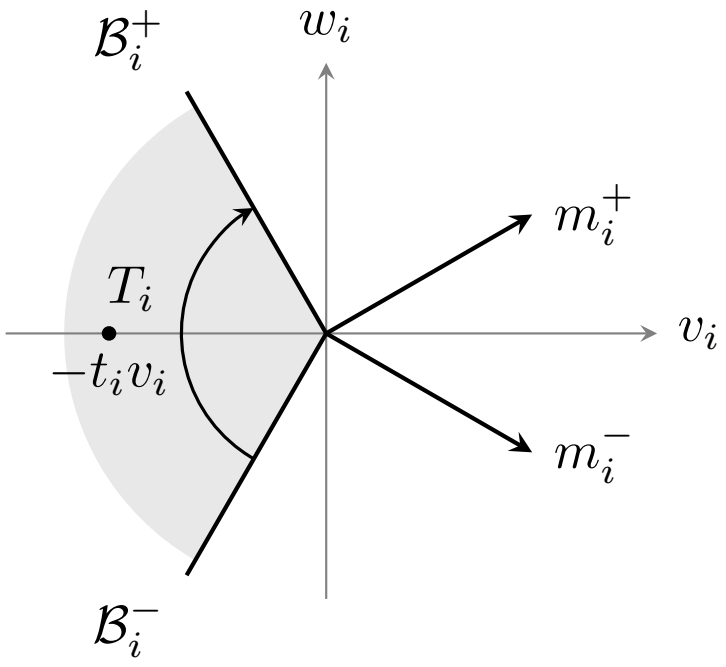
\begin{figure}[ht]
\centering
\begin{tikzpicture}[scale=1.14,>=stealth,font=\small]
\fill[black!9] (0,0)--(120:1.52) arc(120:240:1.52)--cycle;
\draw[->,gray] (-1.86,0)--(1.92,0) node[right,black] {\(v_i\)};
\draw[->,gray] (0,-1.54)--(0,1.57) node[above,black] {\(w_i\)};
\draw[thick] (120:1.62) node[above left] {\(\mathcal B_i^+\)}--(0,0)--(240:1.62) node[below left] {\(\mathcal B_i^-\)};
\draw[->,thick] (0,0)--(30:1.38) node[right]{\(m_i^+\)};
\draw[->,thick] (0,0)--(-30:1.38) node[right]{\(m_i^-\)};
\draw[->,semithick] (240:.84) arc(240:120:.84);
\node[fill=black!9,inner sep=1pt] at (-1.13,.26){\(T_i\)};
\fill (-1.26,0) circle(1.2pt) node[below] {\(-t_i v_i\)};
\end{tikzpicture}
\caption{Projection to \(E_i\). The sector has angle \(2\pi/3\). The rotation takes the lower ray to the upper ray clockwise.}\label{fig:sector}
\end{figure}

Suppose that \(i\) and \(j\) are nonadjacent. By \eqref{eq:strict} the vector \(u=m_i^\epsilon+m_j^\eta\) satisfies
\[
 \pv{u}{u}=2+2\pv{m_i^\epsilon}{m_j^\eta}<0,\qquad \pv{o}{u}<0.
\]
Thus \(u\) is future timelike. For every nonzero future nonspacelike vector \(x\) we have \(\pv{x}{u}<0\). In particular, the two inequalities
\[
 \pv{x}{m_i^\epsilon}\ge0,\qquad \pv{x}{m_j^\eta}\ge0
\]
cannot hold simultaneously, even on the ideal boundary.

We show that \(T_i\mathcal B_i^-=\mathcal B_i^+\). In \(E_i\) the two inequalities of type \(i\) cut out the sector of Figure~\ref{fig:sector}. Its two bounding rays make angles \(4\pi/3\) and \(2\pi/3\) with \(v_i\), respectively. Thus \(T_i\) maps the first ray onto the second. For \(j\) adjacent to \(i\), we have
\[
 \pv{T_i x}{m_j^\pm}=\pv{x}{T_i^{-1}m_j^\pm}=\pv{x}{m_j^\pm}.
\]
For \(j\) nonadjacent to \(i\), both inequalities of type \(j\) are strict on the whole wall with normal \(m_i^+\), by the preceding paragraph. This proves the inclusion \(T_i\mathcal B_i^-\subset\mathcal B_i^+\). Applying the same argument to \(T_i^{-1}\) gives equality.

Both faces are genuine facets. Indeed
\[
 x_i=\frac{o+t_i v_i}{\sqrt{1+t_i^2}}\in E_i^\perp\cap\HH^N
\]
lies on both walls of type \(i\). All the other inequalities are strict there. Moving slightly from \(x_i\) along either bounding ray and normalizing gives a point in the relative interior of the corresponding facet.

We now prove that \(P\) is a fundamental polyhedron. Take a copy \(P_g\) of \(P\) for every \(g\in G(L)\). Identify \(x\in\mathcal B_i^+\cap P_g\) with \(T_i^{-1}x\) in \(P_{gs_i}\). The maps
\[
 P_g\longrightarrow\HH^N,\qquad x\longmapsto\rho(g)x
\]
induce a map \(\mathcal D\) on the resulting space \(Y\).

Consider a point \(x\) of \(P\). The types of the walls containing \(x\) form a clique. When just one wall of type \(i\) contains \(x\), the two copies along this wall give complementary half-balls. When both walls contain \(x\), the three sectors in \(E_i\) fill a disk normal to \(E_i^\perp\). As these planes are mutually orthogonal, the choices for different types are independent. The corresponding copies have distinct labels since the graph product retracts onto the direct product on the clique.

No other identifications occur near \(x\). In fact, the remaining inequalities are strict in each of the indicated copies, by orthogonality or by the separation of nonadjacent walls. For a type with just one wall at \(x\) we can cross back only through the paired wall. For a type with two walls, its three copies exhaust the cyclic subgroup. This gives a ball about the image of \(x\) on which \(\mathcal D\) is an isometry. A smaller closed ball is closed in the quotient, as its preimage is a finite union of closed pieces in the incident copies. Thus \(Y\) is Hausdorff. It admits a countable cover by such charts since it is a quotient of a countable disjoint union of second countable spaces.

We claim that \(Y\) is complete in the induced path metric. If \(x\in\mathcal B_i^-\cap P\), the bisector equality gives
\[
 d(o,T_ix)=d(T_i^{-1}o,x)=d(o,x).
\]
Consequently the function on \(P_g\) given by \(d(o,x)\) is well defined on \(Y\) and is \(1\)-Lipschitz. A Cauchy sequence therefore has representatives in a fixed compact truncation of \(P\). Pass to a subsequence whose coordinates converge to \(x\in P\). Take a ball chart of radius \(r\) about \(x\) in the identity copy and translate it to the copy of a sufficiently late term. This term is within \(r/4\) of the center and the remaining terms are within \(r/4\) of it. They lie in the smaller closed ball of radius \(r/2\), since any path leaving the chart must first reach its boundary. Hence the sequence converges.

Since every pairing face is nonempty, \(Y\) is connected. The local isometry \(\mathcal D\) is now a covering of \(\HH^N\), hence an isometry. The copies of \(P\) give a tessellation. A small ball about \(o\) in the interior of \(P\) is disjoint from all its translates with nonidentity labels. This proves discreteness and faithfulness.

Finally, take \(\xi\in\overline P\cap\partial_\infty\HH^N\). The same finite collection of sectors about the walls through \(\xi\) covers a relative neighborhood of \(\xi\) in the closed Klein ball. Indeed, on future rays each of the one-wall or two-wall conditions is the same planar condition as above, and all other inequalities remain strict in the corresponding copies. Only finitely many translates of \(o\) can lie in this neighborhood. Thus \(\overline P\) is disjoint from the limit set. In the Klein model the closed convex hull of the limit set has precisely that set as its ideal boundary. Its intersection with \(P\) is compact and meets every orbit in the hull. This proves convex cocompactness.
\end{proof}

\section{The three-dimensional Menger compactum}\label{sec:nine}

In this section we prove Theorem~\ref{thm:nine}. We first consider the case \(n=1\). To each facet of \(P_4\) we associate a rotation of order three in \(\HH^9\). We give the \(120\) matrices explicitly and verify the hypotheses of the \KeyLemma{}. In Section~\ref{sec:chain} we pass from \(P_4\) to \(Q_{4,n}\).

\subsection{The facets of the 120-cell}\label{sec:points}

Set \(\obs=(1+\sqrt5)/2\), and let \(x\mapsto x^*\) denote the nontrivial Galois automorphism of \(\QQ(\sqrt5)\), so that \(\obs^*=1-\obs\). The \(120\) vertices \(p_i\in\SSS^3\subset\RR^4\) of the regular \(600\)-cell are given by
\[
 \begin{gathered}
 \{\pm e_j:1\le j\le4\},\qquad
 \left\{\tfrac12(\pm1,\pm1,\pm1,\pm1)\right\},\\
 \left\{\tfrac12(0,\pm1,\pm\obs^{-1},\pm\obs)
       \text{ with even coordinate permutations}\right\},
 \end{gathered}
\]
where \(e_1,e_2,e_3,e_4\) are the standard basis vectors of \(\RR^4\).

By duality, the \(p_i\) give the outward directions of the \(120\) facets \(F_i\) of \(P_4\) \cite{Coxeter,MZ}. We number the vectors in the order of the three families above, starting with \(e_1,-e_1,\ldots,e_4,-e_4\). In the last two families we order the sign strings lexicographically, with \(+\) preceding \(-\). For each sign string in the last family we order the even permutations lexicographically by their index tuples.

Put \(t_{ij}=p_i\cdot p_j\). By the regularity of the \(600\)-cell, we may take \(p_i=e_1\) to find the possible values of \(t_{ij}\) for \(i\ne j\). They are
\begin{equation}\label{eq:values}
 -1,\quad 0,\quad \pm 1/2,\quad \pm\obs/2,\quad \pm(\obs-1)/2 .
\end{equation}
Two facets \(F_i,F_j\) are adjacent if and only if \(p_i,p_j\) are joined by an edge of the \(600\)-cell, that is, if and only if \(t_{ij}=c:=\obs/2\), the largest value in \eqref{eq:values}.

In \(\RR^{9,1}=\RR^{4,1}\oplus\RR^5\), define \(v_i=(a_i,0)\) and \(w_i=(0,b_i)\), where
\begin{equation}\label{eq:normals}
 a_i=\frac{(p_i,\sqrt c)}{\sqrt{1-c}},\qquad
 b_i=\frac{(p_i^*,\sqrt{-c^*})}{\sqrt{1-c^*}} .
\end{equation}

Here \(a_i\) is the outward unit normal to \(F_i\) in \(\RR^{4,1}\). Indeed, in the Klein model the supporting hyperplane of \(F_i\) has equation \(p_i\cdot x=\sqrt c\). For a tetrahedron of the \(600\)-cell with vertices \(p_{i_1},\ldots,p_{i_4}\), the four corresponding hyperplanes meet at
\[
 x=\frac{\sqrt c}{1+3c}(p_{i_1}+\cdots+p_{i_4}),\qquad
 \|x\|^2=\frac{4c}{1+3c}<1.
\]
By polarity these are all the vertices of \(P_4\). Thus \(P_4\) is compact.

In the formula for \(b_i\) we apply the Galois automorphism to the coordinates of \(p_i\) and to \(c\) before taking the positive square roots. Since \(c^*<0\), this gives a unit vector in \(\RR^5\). The two Gram matrices are Galois conjugate. In fact,
\begin{equation}\label{eq:gram}
 \pv{a_i}{a_j}=\frac{t_{ij}-c}{1-c},\qquad
 b_i\cdot b_j=\frac{t_{ij}^*-c^*}{1-c^*}.
\end{equation}
In particular \(\pv{a_i}{a_j}=0\) for adjacent facets, so the dihedral angles of \(P_4\) are all right angles. We have
\[
\pv{v_i}{v_i}=1,\qquad
\pv{w_i}{w_i}=1,\qquad
\pv{v_i}{w_i}=0.
\]
Moreover, if \(F_i\) and \(F_j\) are adjacent facets of \(P_4\), then
\[
\pv{v_i}{v_j}=0,\qquad
\pv{w_i}{w_j}=0,\qquad
\pv{v_i}{w_j}=0,\qquad
\pv{w_i}{v_j}=0.
\]
Hence the planes \(E_i=\operatorname{Span}(v_i,w_i)\) and \(E_j=\operatorname{Span}(v_j,w_j)\) are orthogonal. This verifies the first condition of the \KeyLemma{}.

\subsection{The 120 matrices}\label{subsec:matrices}
We use column vectors. Put \(m=5\), \(J=\operatorname{diag}(I_{m-1},-1)\) and \(H=\operatorname{diag}(J,I_m)\). The time coordinate is the fifth coordinate. We shall use the same convention with \(m=4\) in Section~\ref{sec:explicit-seven}.

Write \(s_i=s_{F_i}\). The rotation associated to \(F_i\) has matrix
\begin{equation}\label{eq:generators}
 T_i=\rho(s_i)=
 \begin{pmatrix}
 I_m-\frac32 a_i a_i^\top J & \frac{\sqrt3}{2}a_i b_i^\top\\[2pt]
 -\frac{\sqrt3}{2}b_i a_i^\top J & I_m-\frac32 b_i b_i^\top
 \end{pmatrix}.
\end{equation}
Since \(a_i^\top J a_i=b_i^\top b_i=1\), the matrix \(T_i\) fixes \(E_i^\perp\) pointwise and acts in the ordered basis \((v_i,w_i)\) as
\[
 \frac12\begin{pmatrix}-1&\sqrt3\\-\sqrt3&-1\end{pmatrix}.
\]
It follows that \(T_i^\top H T_i=H\), \(T_i^3=I_{2m}\), and
\[
 \det(\lambda I_{2m}-T_i)=(\lambda-1)^{2m-2}(\lambda^2+\lambda+1).
\]
For adjacent \(i,j\), \eqref{eq:gram} gives \((T_i-I_{2m})(T_j-I_{2m})=0\) in either order. Hence \(T_iT_j=T_jT_i\). Thus \(s_i\mapsto T_i\) defines a homomorphism \(\rho:\Gamma_{4,1}\to\Isom(\HH^9)\).

Following the notation of the first author in Section~2.2 of \cite{Ma}, we write \(T_i[j_1,\ldots,j_l]\) for the principal submatrix on the indicated rows and columns when all omitted coordinates are fixed with no cross terms. Set \(r=\sqrt{\obs}\), \(s=1/r\), and \(z=\sqrt3\). The vectors in \eqref{eq:normals} take the form
\begin{equation}\label{eq:cols9}
 a_i=\binom{\alpha p_i}{\beta},\qquad
 b_i=\binom{\gamma p_i^*}{\delta},\qquad
 (\alpha,\beta,\gamma,\delta)=(\sqrt2\,r^2,r^3,\sqrt2\,s^2,s^3).
\end{equation}
For \(p_1=e_1\), the only nontrivial block of \(T_1\) is
\[
 T_1[1,5,6,10]=\frac12
 \begin{pmatrix}
 2-3\alpha^2&3\alpha\beta&z\alpha\gamma&z\alpha\delta\\
 -3\alpha\beta&2+3\beta^2&z\beta\gamma&z\beta\delta\\
 -z\alpha\gamma&z\beta\gamma&2-3\gamma^2&-3\gamma\delta\\
 -z\alpha\delta&z\beta\delta&-3\gamma\delta&2-3\delta^2
 \end{pmatrix}.
\]
Equations~\eqref{eq:generators} and~\eqref{eq:cols9} give all \(120\) matrices in the same basis. The fixed point set of \(T_i\) is \(E_i^\perp\cap\HH^9\cong\HH^7\). For the reader's convenience the matrices are available in \href{\matrices/H9.txt}{\texttt{H9.txt}} at \url{https://github.com/GeoTopChristy/3Menger}. The \(i\)-th array is \(4T_i\).

\subsection{Four facets at a vertex}\label{sec:spectral}
Let \(B_1,B_2,B_3,B_4\) be the matrices corresponding to the four facets through a vertex of \(P_4\). For example, take
\[
 B_1=T_1,\qquad B_2=T_{34},\qquad B_3=T_{35},\qquad B_4=T_{36}.
\]
Put \(\omega=(-1+\sqrt3\,\mathrm i)/2\) and \(\bar\omega=\omega^{-1}\). For \(e_j\in\{0,1,-1\}\), let \(k\) be the number of nonzero exponents. Since the four planes of rotation are mutually orthogonal, the product \(\prod_{j=1}^4 B_j^{e_j}\) acts by a rotation through \(\pm2\pi/3\) on each of the \(k\) chosen planes and fixes their orthogonal complement pointwise. Hence
\begin{equation}\label{eq:spectral}
 \det\left(xI_{10}-\prod_{j=1}^4 B_j^{e_j}\right)
       =(x-1)^{10-2k}(x^2+x+1)^k.
\end{equation}
In particular, the common fixed point set of all four generators in \(\HH^9\) is a geodesic.

\begin{center}
\begin{tabular}{@{}ccccccl@{}}
\toprule
Product type & \(1\) & \(\omega\) & \(\bar\omega\)& Trace & Fixed set & Tests\\
\midrule
\(B_iB_j\) &6&2&2&4&\(\HH^5\)&\(600\cdot6=3600\)\\
\(B_iB_jB_l\)&4&3&3&1&\(\HH^3\)&\(600\cdot4=2400\)\\
\(B_1B_2B_3B_4\)&2&4&4&\(-2\)&\(\HH^1\)&\(600\cdot1=600\)\\
\bottomrule
\end{tabular}
\end{center}
The first three numerical columns give the multiplicities of the eigenvalues. Each dodecahedral facet has \(20\) vertices, and four facets pass through each vertex. Thus \(P_4\) has \(120\cdot20/4=600\) vertices. At each vertex there are six pairs, four triples and one quadruple of facets. Each pair occurs at the five vertices of a pentagon and each triple at the two endpoints of an edge. Thus there are \(720\) distinct pairs, \(1200\) triples and \(600\) quadruples.

We also checked the products at all \(600\) vertices by exact matrix multiplication. Put \(h=\sqrt2\) and
\[
 D=\operatorname{diag}(1,1,1,1,hr,z,z,z,z,zhr)
\]
Then \(4D^{-1}T_iD\) has entries in \(\ZZ[\obs]\) by \eqref{eq:generators} and \eqref{eq:cols9}. For each product \(A\) in the table we checked that \(A^3=I_{10}\) and \(\tr A=10-3k\). Since \(x^3-1\) has distinct roots and \(A\) is real, the multiplicities of \(\omega\) and \(\bar\omega\) are equal and the trace determines both. This gives an independent check of \eqref{eq:spectral}.

\subsection{Proof of Theorem~\ref*{thm:nine} for \(n=1\)}\label{sec:one-cell}

It remains to verify the last two conditions of the \KeyLemma{}. Take \(o=e_5\in\HH^9\). By \eqref{eq:cols9}, \(\pv{o}{v_i}=-\beta<0\) and \(\pv{o}{w_i}=0\) for every \(i\). The bisectors of \([o,T_i^{\pm1}o]\) have outward unit normals \(m_i^\pm=(\sqrt3\,v_i\pm w_i)/2\).

Suppose \(F_i\) and \(F_j\) are disjoint. By \eqref{eq:gram}, the largest of the four inner products \(\pv{m_i^\epsilon}{m_j^\eta}\) is
\[
 \tfrac34\,\frac{t_{ij}-c}{1-c}
 +\tfrac14\left|\frac{t_{ij}^*-c^*}{1-c^*}\right|.
\]
For \(t_{ij}=1/2\) the two quotients are \(-\obs\) and \(\obs-1\), respectively. For each smaller value of \(t_{ij}\) in \eqref{eq:values}, the first quotient is at most \(-\obs^2\), and the second has absolute value at most \(1\) since \(b_i,b_j\) are unit vectors. Thus the maximum over all disjoint pairs is
\[
 -\frac{1+2\obs}{4}<-1 .
\]
The subgroup generated by two nonadjacent generators is isomorphic to \(C_3*C_3\), as is seen by sending all the other generators to the identity. Thus \(\Gamma_{4,1}\) is not virtually cyclic. By the \KeyLemma{}, \(\rho\) is a discrete, faithful, convex cocompact representation in \(\Isom(\HH^9)\). Its image is nonelementary since it contains a nonabelian free group.

We now identify the limit set of \(\rho(\Gamma_{4,1})\). We give the argument for a general chamber \(Q\), since we shall also use it for the polyhedra in Section~\ref{sec:seven}.

Recall that a simplicial complex is flag if every clique spans a simplex. Let \(Q\) be a compact simple right-angled polytope in \(\HH^d\), \(d=3,4\). Suppose the inner products of distinct outward unit normals are nonpositive. We claim that \(L(Q)\) is flag. Indeed, let \(a_j\), \(j\in J\), be the normals to a collection of pairwise incident facets. They are orthonormal. For an interior point \(x\in Q\), the vector
\[
 y=x-\sum_{j\in J}\pv{x}{a_j}a_j
\]
is orthogonal to all \(a_j\), \(j\in J\). It is future timelike since \(\pv{y}{y}=\pv{x}{y}=-1-\sum_{j\in J}\pv{x}{a_j}^2<0\). Its inner products with the remaining outward normals are strictly negative. Normalizing \(y\) gives a point common to all the chosen facets. This proves the claim. In particular, \(L(P_4)\) is flag by \eqref{eq:gram}.

Suppose now that \(L(Q)\) is flag. By the Poincar\'e polyhedron theorem \(Q\) is a fundamental chamber for \(W_Q\). Take one copy of \(Q\) for each \(g\in G(L(Q))\). For each facet \(F\) of \(Q\), identify by the identity map the three copies of \(F\) in the chambers indexed by \(g,gs_F,gs_F^2\).

This is the chamber system of the right-angled building of type \(W_Q\) described in Example~20.1.10 of \cite{Davis}. To find the Weyl distance from \(g\) to \(h\), take a reduced word for \(g^{-1}h\) and replace each nontrivial syllable by its facet reflection. By Green's normal form theorem \cite[Theorem~3.9]{Green}, different reduced words give the same element of \(W_Q\). The word in the reflections is reduced, since a cancellation after commuting letters would allow the corresponding syllables to be combined.

Let us check that the geometric realization is the one used in Section~1 of \cite{DO}. The spherical subsets of the Coxeter generators are precisely the cliques. Since \(Q\) is simple and its nerve is flag, taking intersections identifies these subsets, including the empty set, with the nonempty faces of \(Q\) in reverse order. Thus the barycentric subdivision of \(Q\) is the Davis chamber. The apartments are tessellations of \(\HH^d\) by copies of \(Q\), and the resulting space \(X\) is \(\operatorname{CAT}(-1)\).

A point in the relative interior of a codimension-\(k\) face belongs to \(3^k\) chambers, indexed by a coset of the product of the \(k\) corresponding vertex groups. Hence \(X\) is locally finite and thick. Left multiplication is simply transitive on chambers and gives a proper cocompact action with quotient \(Q\). We write \(X_{d,n}\) for \(X\) when \(Q=Q_{d,n}\).

By the Main Theorem of Dymara and Osajda \cite{DO}, \(\partial X\cong\mu^{d-1}\). For any discrete, faithful, convex cocompact representation of \(G(L(Q))\) with limit set \(\Lambda\), the orbit maps to \(X\) and to the convex hull of \(\Lambda\) are quasi-isometries by \cite[Proposition~I.8.19]{BH}. Since the ideal boundary of this hull is \(\Lambda\), Theorem~III.H.3.9 of \cite{BH} gives
\[
 \Lambda\cong\partial G(L(Q))\cong\partial X\cong\mu^{d-1}.
\]
Taking \(Q=P_4\), we obtain
\[
 \Lambda_{\HH^9}(\Gamma_{4,1})\cong\partial\Gamma_{4,1}
 \cong\partial X_{4,1}\cong\mu^3 .
\]
This proves Theorem~\ref{thm:nine} for \(n=1\).

\subsection{A chain of 120-cells}\label{sec:chain}
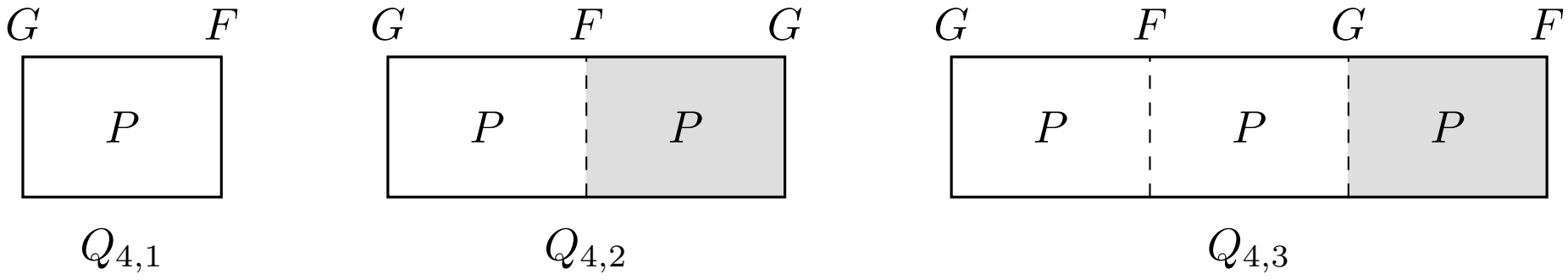
\begin{figure}[ht]
\centering
\begin{tikzpicture}[x=1.55cm,y=.95cm,font=\small]
\foreach \k/\pos in {1/0,2/2.85,3/7.25}{
 \begin{scope}[xshift=\pos cm]
 \ifnum\k>1
  \fill[black!13] (\k-1,0) rectangle (\k,1.15);
 \fi
 \foreach \i in {1,...,\k}{
  \node at (\i-.5,.575) {\(P\)};
  \ifnum\i<\k
   \draw[dashed] (\i,0)--(\i,1.15);
  \fi
  \ifodd\i
   \node[above] at (\i,1.15) {\(F\)};
  \else
   \node[above] at (\i,1.15) {\(G\)};
  \fi
 }
 \draw[semithick] (0,0) rectangle (\k,1.15);
 \node[above] at (0,1.15) {\(G\)};
 \node[below] at (\k/2,-.12) {\(Q_{4,\k}\)};
 \end{scope}
}
\end{tikzpicture}
\caption{Each \(P\) is a copy of the \(120\)-cell. The new copy is shaded. Dashed lines indicate the gluing facets.}\label{fig:chain}
\end{figure}

Let \(F,G\) be two disjoint facets of the right-angled 120-cell \(P_4\). We reflect \(P_4\) in \(F\), the second copy in the image of \(G\), the third copy in the image of \(F\), and so on. See Figure~\ref{fig:chain}.

Let \(P\) be the last copy in \(Q_{4,n}\), \(S\) the facet of \(P\) used for the next reflection and \(H\) the supporting hyperplane of \(S\). If \(R_H\) denotes reflection in \(H\), then
\[
 Q_{4,1}=P_4,\qquad Q_{4,n+1}=Q_{4,n}\cup R_H(P).
\]
Since \(F\) and \(G\) are disjoint, each new copy retains its other marked facet. Thus \(S\) is always a regular dodecahedral facet of \(Q_{4,n}\).

For the first copy take the vectors in \eqref{eq:normals}. Let \(a,b\) be the vectors associated to \(S\). For each facet of \(P\) with vectors \(a_i,b_i\), we assign to its image in \(R_H(P)\) the vectors
\begin{equation}\label{eq:recur}
 a'_i=a_i-2\pv{a_i}{a}a,\qquad
 b'_i=b_i-2(b_i\cdot b)b.
\end{equation}
For each of the twelve facets adjacent to \(S\), we have \(\pv{a_i}{a}=b_i\cdot b=0\). Each such facet joins its image along a pentagon, and \eqref{eq:recur} gives the same pair of vectors on both sides. We omit \(S\) and define the rotations by \eqref{eq:generators}.

\begin{lemma}\label{lem:glue}
For every \(n\ge1\), \(Q_{4,n}\) is a compact simple right-angled polytope with flag nerve. The two systems of vectors satisfy
\[
 \pv{a_i}{a_j}\in\ZZ[\obs],\qquad b_i\cdot b_j=\pv{a_i}{a_j}^* .
\]
The planes corresponding to adjacent facets are orthogonal. The bisectors corresponding to distinct nonadjacent facets satisfy \eqref{eq:strict}.
\end{lemma}

\begin{proof}
We argue by induction on \(n\), showing also that the supporting hyperplanes of disjoint facets are at distance at least \(\delta_0=\operatorname{arcosh}\obs\). For \(P_4\) their outward normals have inner product at most \(-\obs\) by \eqref{eq:gram}. Also,
\[
 \pv{a_i}{a_j}=(2t_{ij}-\obs)\obs^2\in\ZZ[\obs],
\]
since \(2t_{ij}\in\ZZ[\obs]\) and \(2-\obs=\obs^{-2}\). The other assertions for \(P_4\) follow from Sections~\ref{sec:points} and~\ref{sec:one-cell}.

Suppose the assertions hold for \(Q_{4,n}\). The twelve faces of \(S\) are cut out by hyperplanes perpendicular to \(H\). The corresponding half-spaces contain \(Q_{4,n}\) and are preserved by \(R_H\), so they also contain \(R_H(P)\). In \(H\) they cut out precisely \(S\). Thus a segment joining the two polytopes meets \(H\) in \(S\), proving convexity of their union.

Along each pentagon of \(S\) the two right angles add up to \(\pi\). At any point of \(S\) the gluing removes the bounding hyperplane \(H\), leaving at most three mutually perpendicular bounding hyperplanes. Thus no vertex of \(S\) remains a vertex and the union is again compact, simple and right-angled.

For the Gram matrices we keep the vectors of all copies, including those of the facets used for gluing. For a new vector \(a_i'\) and any old vector \(a_j\), \eqref{eq:recur} gives
\[
 \pv{a_i'}{a_j}=\pv{a_i}{a_j}-2\pv{a_i}{a}\pv{a}{a_j}.
\]
The same formula holds for the \(b_i\)'s. Two new vectors retain their original inner product. Thus integrality and Galois conjugacy follow by induction. In particular, adjacent facets give orthogonal planes of rotation.

It remains to check the distance estimate and \eqref{eq:strict}. For two facets coming from the same piece both inner products are unchanged. Since every facet meeting \(S\) extends across \(H\), we need only consider two facets disjoint from \(S\), one in each piece. By induction their supporting hyperplanes lie on opposite sides of \(H\), each at distance at least \(\delta_0\) from \(H\). Thus their distance \(\ell\) is at least \(2\delta_0\). Since both inward half-spaces contain \(H\), the outward normals satisfy
\[
 \pv{a_i}{a_j}=-\cosh\ell\le -\cosh(2\delta_0)=1-2\obs^2 .
\]
Since \(b_i,b_j\) are unit vectors, for every choice of signs we have
\[
 \pv{m_i^\epsilon}{m_j^\eta}\le \tfrac34(1-2\obs^2)+\tfrac14<-1 .
\]
All off-diagonal entries of the Lorentzian Gram matrix are nonpositive. Thus the nerve is flag by the projection argument in Section~\ref{sec:one-cell}.
\end{proof}

The convexity argument and the bound \(\ell\ge2\delta_0\) work in any dimension. We use both in Section~\ref{sec:lobell}.

The center of the first \(120\)-cell is interior to \(Q_{4,n}\) and orthogonal to the Euclidean summand. The two end facets are disjoint, so the corresponding vertex groups generate a copy of \(C_3*C_3\). By the \KeyLemma{} we obtain a discrete, faithful, convex cocompact representation
\[
 \rho_{4,n}:\Gamma_{4,n}\longrightarrow\Isom(\HH^9).
\]
By Section~\ref{sec:one-cell} its limit set is homeomorphic to \(\mu^3\). We identify each subgroup with its image whenever the representation is understood.

\subsection{A quasi-isometry invariant}\label{sec:lp}
It remains to distinguish the groups \(\Gamma_{4,n}\) up to quasi-isometry. We shall use the following consequence of a theorem of L\'opez Neumann \cite{LN}.

Let \(Q\subset\HH^d\), \(d=3,4\), be a compact simple right-angled polytope with flag nerve. Put \(W=W_Q\) and denote by \(|w|\) the length of \(w\in W\) with respect to the reflections in the facets of \(Q\). Write
\[
 A_W(z)=\sum_{w\in W}z^{|w|},\qquad
 \lambda(W)=\limsup_{j\to\infty}\bigl|\{w\in W : |w|=j\}\bigr|^{1/j}.
\]
We claim that for fixed \(d\) the quasi-isometry class of \(G(L(Q))\) determines \(\lambda(W)\).

Let \(X\) be the building with chamber \(Q\) constructed in Section~\ref{sec:one-cell}. Its barycentric subdivision is the Davis realization. The nerve of \(W\) is the triangulated \((d-1)\)-sphere dual to \(\partial Q\). In particular it is an orientable, gallery-connected pseudomanifold. Thus \(W\) is of type PM as in Example~3.5 of \cite{LN}.

Since exactly three chambers meet at each panel, the building is regular. In the notation of L\'opez Neumann, \(q_s=2\) for every facet reflection \(s\). Hence \(q_w=2^{|w|}\) and \(e_{\mathbf q}(W)=\log_2\lambda(W)\) by the remark following Proposition~2.12 of \cite{LN}.

By Theorem~3.7 of \cite{LN}, the critical exponent for the top-dimensional \(\ell^p\)-homology of \(X\) is
\begin{equation}\label{eq:lp-growth}
 \theta(X)=\inf\{p>1:\ell^p H_d(X;\RR)\ne0\}=1+\log_2\lambda(W).
\end{equation}
The subdivision has bounded geometry by local finiteness and cocompactness. Since balls in the \(\operatorname{CAT}(-1)\) space \(X\) are convex, \(X\) is uniformly contractible and hence uniformly \(\RR\)-acyclic. By Theorem~2.3 of \cite{LN}, \(\ell^p H_d(X;\RR)\) is invariant under quasi-isometries for \(1<p<\infty\). See also \cite{Bourdon16,BP03} for cohomology. As \(G(L(Q))\) acts geometrically on \(X\), the claim follows from \eqref{eq:lp-growth}.

By Lemma~\ref{lem:glue} we can take \(Q=Q_{4,n}\). We shall also apply \eqref{eq:lp-growth} to the facet \(Q_{3,n}\) in Section~\ref{sec:manyseven} and to the polyhedron \(D_n\) in Section~\ref{sec:lobell}.

If we fix \(Q=P_3\) or \(P_4\) and replace \(C_3\) by \(C_q\), \(q\ge3\), the boundary is still \(\mu^{d-1}\) by \cite{DO}. Now \(q_s=q-1\), so the critical exponent is \(1+\log\lambda(W)/\log(q-1)\). As \(W\) has exponential growth, this decreases strictly with \(q\). Infinitely many quasi-isometry classes also follow from Theorem~3.1 of \cite{Clais}, since these boundaries are arcwise connected and their conformal dimensions tend to infinity with \(q\).

\subsection{Quasi-isometry classes in dimension nine}\label{sec:growth}

To compute the growth of \(W_{d,n}\), let \(c_j\) denote the number of \(j\)-cliques in its dual nerve \(L(Q_{d,n})\), with \(c_0=1\). We recall the right-angled case of Steinberg's formula \cite[Proposition~17.4.2]{Davis}:
\begin{equation}\label{eq:growth}
 A_{W_{d,n}}(z)^{-1}=\sum_{j=0}^d c_j\left(\frac{-z}{1+z}\right)^j .
\end{equation}
Indeed the possible last letters of a nonidentity element form a nonempty clique. Fix any clique \(T\). Every coset \(wW_T\) has a shortest representative \(w_0\). No letter of \(T\) can end a reduced expression for \(w_0\). Appending any subset of \(T\) therefore gives a reduced expression, by the graph-product normal form. These words exhaust \(wW_T\), and only the longest element has every letter of \(T\) as a possible last letter. Hence the series counting elements with descent set containing \(T\) is \(A_{W_{d,n}}(z)z^{|T|}/(1+z)^{|T|}\), and the alternating sum over all cliques counts only the identity. Because \(L(Q_{d,n})\) is flag, \(c_j\) is the number of codimension-\(j\) faces of \(Q_{d,n}\).

\begin{proof}[Completion of the proof of Theorem~\ref{thm:nine}]
At each step the two copies of the gluing facet disappear and the twelve pairs of adjacent facets join. This adds \(120-2-12=106\) facets. The \(20\) vertices of the gluing facet cease to be vertices, so we gain \(600-2\cdot20=560\) vertices. Thus \(Q_{4,n}\) has \(m\) facets and \(v\) vertices, where
\[
 m=120+106(n-1)=106n+14,\qquad v=600+560(n-1)=560n+40 .
\]
By simplicity and Euler's formula, \(Q_{4,n}\) has \(2v\) edges and \(m+v\) two-faces. Substituting into \eqref{eq:growth} gives
\[
 A_{W_{4,n}}(z)=\frac{(1+z)^4}
 {1-(106n+10)z+(348n+18)z^2-(106n+10)z^3+z^4}.
\]
Let \(u_{4,n}\) be the larger root of
\[
 u^2-(106n+10)u+348n+16=0 .
\]
Evaluating this quadratic at \(u=2\) and \(u=4\) yields \(136n>0\) and \(-76n-8<0\), so its smaller root lies in \((2,4)\) and \(u_{4,n}>4\). Substituting \(u=z+z^{-1}\) factors the denominator of \(A_{W_{4,n}}(z)\) into two reciprocal quadratics \(1-uz+z^2\), each with two positive reciprocal roots. The smallest positive root comes from \(u_{4,n}\) and is a genuine pole of \(A_{W_{4,n}}(z)\) since the numerator is positive there.

Increasing \(n\) by \(1\) changes the value of the quadratic at any \(u>4\) by \(348-106u<0\), so \(u_{4,n}\) strictly increases with \(n\). By \eqref{eq:lp-growth},
\begin{equation}\label{eq:threshold}
 \lambda(W_{4,n})=\frac{u_{4,n}+\sqrt{u_{4,n}^2-4}}2,\qquad
 \theta(X_{4,n})=1+\log_2\lambda(W_{4,n}),
\end{equation}
so \(\theta(X_{4,n})\) strictly increases with \(n\). Thus the groups \(\Gamma_{4,n}\) are pairwise non-quasi-isometric.
\end{proof}

\subsection{Adjoint traces in dimension nine}\label{sec:trace-nine}
We used the two real embeddings of \(\QQ(\sqrt5)\) to construct the rotations of the \(120\)-cell. It is natural to ask whether the groups so obtained are contained in arithmetic lattices.

For each isometry we use its unique Lorentz representative preserving the future sheet. For a subgroup \(\Gamma<\Isom(\HH^N)\), the ring generated over \(\ZZ\) by \(\tr(\Ad A)\), \(A\in\Gamma\), is its \emph{adjoint trace ring}. Its field of fractions is the \emph{adjoint trace field}. Using \(\tr A\) in place of \(\tr(\Ad A)\) defines the ordinary trace ring.

We calculate the characteristic polynomial of a product of two of our rotations in \(\HH^N\) for \(N=9\) or \(7\). We shall use the same formula in Section~\ref{sec:trace-seven}. Let \(H\) be the matrix of the Lorentzian form. Put \(P_i=(v_i,w_i)\) and \(P_i^\dagger=P_i^\top H\). Then \eqref{eq:generators} reads
\[
 T_i=I+P_iBP_i^\dagger,\qquad
 B=\tfrac12\begin{pmatrix}-3&\sqrt3\\-\sqrt3&-3\end{pmatrix}.
\]
Since the \(v_i\)'s and the \(w_i\)'s belong to orthogonal summands, we have \(D_{ij}=P_i^\dagger P_j=\operatorname{diag}(g_{ij},b_{ij})\), where
\(g_{ij}=\pv{v_i}{v_j}\) and \(b_{ij}=\pv{w_i}{w_j}\).

Consider \(A=T_iT_j\). Put \(D=D_{ij}=\operatorname{diag}(g,b)\), \(R=I_2+B\) and \(X=BD\). For \(P=(P_i,P_j)\) and \(P^\dagger=P^\top H\) we have
\[
 A=I+P L P^\dagger,\qquad
 L=\begin{pmatrix}B&BDB\\0&B\end{pmatrix},\qquad
 I_4+L P^\dagger P=\begin{pmatrix}R+X^2&XR\\X&R\end{pmatrix}=M .
\]
By the identity \(\det(I+UV)=\det(I+VU)\), we have
\[
 \det(xI-A)=(x-1)^{N-3}\det(xI_4-M).
\]
This holds even when \(P_i\) and \(P_j\) have a common column, as will occur below.

Since \(A\) is orthogonal for \(H\) and has determinant one, the quartic factor is reciprocal. Put \(h=g^2+b^2\) and \(k=gb\). Then
\begin{equation}\label{eq:pairpoly}
\begin{aligned}
 \det(xI_4-M)&=x^4-tx^3+ux^2-tx+1,\\
 t&=-2+\tfrac94h-\tfrac32k,\qquad
 u=3-\tfrac92h-3k+9k^2 .
\end{aligned}
\end{equation}
Indeed \(t=2\tr R+\tr(X^2)\). Using
\(\tr(M^2)=2\tr(R^2)+4\tr(RX^2)+\tr(X^4)\), we obtain
\[
 u=\tfrac12\bigl(t^2-\tr(M^2)\bigr)
   =3+2\tr(R^{-1}X^2)+(\det X)^2 .
\]
Here \(R^{-1}B=-B^\top\) and \(\det X=3k\), which gives the stated formula.

The Lorentzian form identifies \(\mathfrak{so}(N,1)\) with \(\bigwedge^2\RR^{N,1}\) equivariantly. Thus for every isometry \(A\) we have
\begin{equation}\label{eq:adtrace}
 \tr(\Ad A)=\tfrac12\bigl((\tr A)^2-\tr(A^2)\bigr).
\end{equation}

The following observation will also be used for both families in dimension seven.

\begin{lemma}\label{lem:integral}
Let \(\Gamma<\Isom(\HH^N)\), where \(N=7\) or \(9\). If a finite-index subgroup of \(\Gamma\) is conjugate into an arithmetic lattice, then \(\tr(\Ad A)\) is an algebraic integer for every \(A\in\Gamma\).
\end{lemma}

\begin{proof}
After conjugation suppose \(\Gamma_0<\Gamma\) has finite index and lies in an arithmetic lattice \(\mathcal L\). Given \(A\in\Gamma\), some positive power belongs to \(\Gamma_0\) and, on squaring if necessary, to the identity component of the ambient group. The identity component \(\Isom^+(\HH^N)\) is simple with trivial center and has no nontrivial compact normal subgroup. By Definition~5.1.19 of \cite{Morris}, the lattice in this component is commensurable with the image of a group of integral points under a surjective Lie group homomorphism with compact kernel. Passing to a further power to enter the intersection of these commensurable groups, we obtain a lift \(b\) of \(A^m\) preserving a full lattice \(L_0\) in a faithful linear realization of the source group.

Conjugation by \(b\) preserves \(\operatorname{End}_{\ZZ}(L_0)\). On the real endomorphism space it preserves the Lie algebra of the source and the Lie algebra of the kernel. Its action on their quotient is \(\Ad(A^m)\). Hence each eigenvalue of \(\Ad(A^m)\) is an eigenvalue of an integral matrix. For every eigenvalue \(\alpha\) of \(\Ad A\), the number \(\alpha^m\) is therefore an algebraic integer. By transitivity of integrality, so is \(\alpha\). Taking the sum proves the lemma.
\end{proof}

\begin{proposition}\label{prop:trace}
For every \(n\ge1\), the ordinary and adjoint trace rings of \(\rho_{4,n}(\Gamma_{4,n})\) are both \(\ZZ[1/2]\). In particular the adjoint trace field is \(\QQ\). No finite-index subgroup of this image is conjugate into an arithmetic lattice in \(\Isom(\HH^9)\).
\end{proposition}

\begin{proof}
By Lemma~\ref{lem:glue} we have
\[
 g_{ij}\in\ZZ[\obs],\qquad D_{ij}=\operatorname{diag}(g_{ij},g_{ij}^*) .
\]
We first show that the ordinary trace of every word in the generators belongs to \(\ZZ[1/2]\). Since \(T_i^{-1}=T_i^2\), we may use positive words. Expanding a product and using cyclicity of the trace reduces the calculation, apart from the identity term, to sums of terms
\begin{equation}\label{eq:traceword}
 \tr\bigl(B D_{i_1 i_2}B D_{i_2 i_3}\cdots B D_{i_l i_1}\bigr).
\end{equation}
In each summand of a diagonal entry of this product the number of changes between the two indices is even. Hence \(\sqrt3\) occurs to an even power in every summand. Thus \eqref{eq:traceword} belongs to \(\ZZ[\obs,1/2]\).

Extend the automorphism \(*\) to \(\QQ(\sqrt5,\sqrt3)\) by fixing \(\sqrt3\). Its action on each factor in \eqref{eq:traceword} is conjugation by \(\left(\begin{smallmatrix}0&1\\-1&0\end{smallmatrix}\right)\), since this matrix commutes with \(B\) and interchanges the diagonal entries of \(D_{ij}\). Thus the trace is fixed by \(*\). The fixed subring of \(\ZZ[\obs,1/2]\) is \(\ZZ[1/2]\), as is seen by writing each element as \(a+b\obs\) with \(a,b\in\ZZ[1/2]\). This proves the required upper bound for ordinary traces and hence, by \eqref{eq:adtrace}, for adjoint traces.

For the reverse inclusion, consider the two products \(T_{60}T_{106}\) and \(T_{36}T_{84}\) in the first \(120\)-cell. By our numbering,
\[
 p_{60}\cdot p_{106}=p_{36}\cdot p_{84}=\tfrac12 .
\]
For \(n\ge2\) only the first gluing removes a facet of the first copy. Indeed all later gluings take place beyond the first gluing hyperplane. A facet which joins its reflected copy retains both vectors by \eqref{eq:recur}. Since the two pairs have no common index, at least one pair survives for every \(n\).

Let \(A\) be a surviving product. By \eqref{eq:gram} we have \(D=\operatorname{diag}(-\obs,\obs-1)\). Thus \(h=3\), \(k=-1\), and \eqref{eq:pairpoly} gives \(t=25/4\), \(u=3/2\). The squares of the four roots of the quartic have sum \(t^2-2u\) and second elementary symmetric function \(u^2-2t^2+2\). It follows that
\[
 \tr A=\frac{49}4,\qquad
 \tr(A^2)=\frac{673}{16},\qquad
 \tr(A^4)=\frac{372289}{256}.
\]
By \eqref{eq:adtrace},
\begin{equation}\label{eq:trace-nine}
 \tr(\Ad A)=54,\qquad \tr(\Ad(A^2))=\frac{315}2 .
\end{equation}
Now \(49/4-12=1/4\) and \(315/2-157=1/2\), so both rings contain \(1/2\). The second trace in \eqref{eq:trace-nine} is rational and is not an integer. Lemma~\ref{lem:integral} applied to \(A^2\) proves the last assertion.
\end{proof}

\section{The two-dimensional Menger compactum}\label{sec:seven}

We first prove Theorem~\ref{thm:seven} by restricting the action in Theorem~\ref{thm:nine} to a copy of \(\HH^7\). We then give another construction in \(\HH^7\), starting with a L\"obell polyhedron.

\subsection{Restriction to a facet}\label{sec:restriction}
Let \(F\) be a facet of a four-dimensional chamber \(Q\) constructed above. A facet meeting \(F\) cuts out a face of \(F\). By flagness two such faces meet if and only if the corresponding facets meet. Thus the link of \(F\) in \(L(Q)\) is the full subcomplex \(L(F)\) on the neighbors of \(F\). Killing the other generators gives a retraction onto the subgroup \(\Delta_F\) generated by these neighbors. In particular,
\begin{equation}\label{eq:link}
 \Delta_F=G(L(F)),\qquad
 \langle s_F,\Delta_F\rangle=\langle s_F\rangle\times\Delta_F.
\end{equation}

\begin{lemma}\label{lem:slice}
Let \(\rho:G(L(Q))\to\Isom(\HH^9)\) be a discrete, faithful, convex cocompact representation, and let \(M=\Fix(\rho(s_F))\). Then the restriction of \(\Delta_F\) to \(M\) has discrete image and finite kernel, the image is convex cocompact, and
\[
 \Lambda_M(\Delta_F)=\Lambda_{\HH^9}(G(L(Q)))\cap\partial_\infty M.
\]
\end{lemma}

\begin{proof}
Write \(\Gamma=\rho(G(L(Q)))\), \(T=\rho(s_F)\), and identify \(\Delta_F\) with its image in \(\Gamma\).
We first show that
\begin{equation}\label{eq:central}
 Z_\Gamma(T)=\langle T\rangle\times\Delta_F .
\end{equation}
Write a reduced word for an element of the graph product as \(wu\), where \(u\) is a longest possible terminal word in the star of \(F\), allowing interchanges of commuting syllables. The word \(u\) centralizes \(s_F\). If \(w\) is nonempty, no possible last syllable of \(w\) has type in this star. Thus \(ws_Fw^{-1}\) is reduced. Indeed, the first combination of two syllables would either involve the middle syllable \(s_F\), or join syllables on opposite sides of it. In either case a syllable of \(w\) of type equal or adjacent to \(F\) could be moved to its end. The normal form theorem \cite{Green} and faithfulness now give \eqref{eq:central}.

Put
\[
 C=\Hull_{\HH^9}(\Lambda_{\HH^9}(\Gamma)),\qquad Y=C\cap M .
\]
The circumcenter of a \(T\)-orbit in \(C\) belongs to \(Y\). Thus \(Y\) is a nonempty closed convex set. We claim that \(\Delta_F\) acts cocompactly on \(Y\).

Choose a compact set \(K\subset C\) with \(\Gamma K=C\). For any \(y\in Y\), write \(y=gk\) with \(g\in\Gamma\) and \(k\in K\). Then \(g^{-1}Tg\cdot k=k\), so \(g^{-1}Tg\) lies in the finite set \(\{h\in\Gamma : hK\cap K\ne\varnothing\}\). Choosing representatives \(g_1,\ldots,g_b\) for the conjugates that occur, \(g^{-1}Tg=g_j^{-1}Tg_j\) implies \(gg_j^{-1}\in Z_\Gamma(T)\), whence
\[
 Y=Z_\Gamma(T)\left(Y\cap\bigcup_{j=1}^b g_j K\right).
\]
Since \(T\) fixes \(Y\) pointwise, we may replace the centralizer in this equality by \(\Delta_F\). This proves the claim. The action of \(\Delta_F\) on \(M\) is proper, as every compact set in \(M\) is compact in \(\HH^9\). Thus the restricted group is discrete and the kernel is finite.

Fix \(x\in Y\). Cocompactness gives a uniform bound for the distance of every point of \(Y\) from \(\Delta_F x\). An orbit sequence stays in \(Y\), and points tending to infinity on any ray of \(Y\) can be approximated within this bound by orbit points. Thus \(\Lambda_M(\Delta_F)=\partial_\infty Y\). The closed convex hull of this limit set in \(M\) is a closed invariant subset of \(Y\), so its quotient is compact.

Finally, suppose \(\xi\in\Lambda_{\HH^9}(\Gamma)\cap\partial_\infty M\). Since \(\partial_\infty C=\Lambda_{\HH^9}(\Gamma)\), the geodesic ray from \(x\) to \(\xi\) lies in \(C\). It lies in \(M\) as well. Thus \(\xi\in\partial_\infty Y\). The reverse inclusion is immediate, and we have
\[
 \Lambda_M(\Delta_F)=\partial_\infty Y
 =\partial_\infty C\cap\partial_\infty M
 =\Lambda_{\HH^9}(\Gamma)\cap\partial_\infty M .\qedhere
\]
\end{proof}

\begin{proof}[Proof of Theorem~\ref{thm:seven} for \(n=1\)]
For the representation of \(\Gamma_{4,1}\) in Section~\ref{sec:one-cell} we have
\[
 M_F=E_F^\perp\cap\HH^9\cong\HH^7 .
\]
For every facet \(F_j\) adjacent to \(F\), we have \(E_j\subset E_F^\perp\), so \(T_j\) fixes \(E_F\) pointwise. Consequently, any element of \(\Delta_F\) acting trivially on \(M_F\) acts trivially on all of \(\RR^{9,1}\), proving faithfulness on restriction. Since \(F\cong P_3\), we have \(\Delta_F\cong\Gamma_{3,1}\). The nerve of \(F\) is the link of \(F\) in \(L(P_4)\), hence flag. By Section~\ref{sec:one-cell}, \(\partial\Delta_F\cong\mu^2\). Lemma~\ref{lem:slice} gives the asserted equality of limit sets.
\end{proof}

\subsection{The twelve rotations associated to the dodecahedron}\label{sec:explicit-seven}
We now identify the restricted generators explicitly. Take \(F=F_1\), with \(p_1=e_1\in\RR^4\). For each facet \(F_j\) meeting \(F_1\), write \(p_j=(c,\xi_j)\) with \(\xi_j\in\RR^3\), and set
\begin{equation}\label{eq:permutation}
 (j_1,\ldots,j_{12})=(36,60,34,35,59,82,58,83,107,106,84,108).
\end{equation}
With the numbering of the faces in Figure~1 of \cite{Ma}, the twelve vertices \(q_i=2\obs\,\xi_{j_i}\) of the icosahedron are given by
\[
 \begin{pmatrix}q_1^\top\\q_2^\top\\q_3^\top\\q_4^\top\\q_5^\top\\q_6^\top\end{pmatrix}
 =
 \begin{pmatrix}
 1&\obs&0\\-1&\obs&0\\0&1&\obs\\
 \obs&0&1\\\obs&0&-1\\0&1&-\obs
 \end{pmatrix},
 \qquad q_{13-i}=-q_i\quad(1\le i\le6).
\]
In the two summands we number the coordinates separately. We choose the following ordered orthonormal bases of \(a_1^\perp\subset\RR^{4,1}\) and \(b_1^\perp\subset\RR^5\), respectively:
\begin{equation}\label{eq:basis}
 \begin{aligned}
 &e_2,\ e_3,\ e_4,\ \beta e_1+\alpha e_5,\\
 &-e_2,\ -e_3,\ -e_4,\ -\delta e_1+\gamma e_5 .
 \end{aligned}
\end{equation}
The last vector of the first row is future unit timelike. Let \(U:\RR^{7,1}\to\RR^{9,1}\) be the isometric embedding whose columns are these eight basis vectors in the corresponding summands. By \eqref{eq:cols9}, the coordinates of \(a_{j_i}\) and \(b_{j_i}\) in these bases are
\begin{equation}\label{eq:cols7}
 \widehat a_i=\frac1{\sqrt2}\binom{q_i}{r},\qquad
 \widehat b_i=\frac1{\sqrt2}\binom{q_i^*}{s},
\end{equation}
since the first three coordinates are \(\alpha\xi_{j_i}\) and \(-\gamma\xi_{j_i}^*\), while the fourth coordinates are \(\alpha\beta(1-c)=\sqrt c\) and \(\gamma\delta(1-c^*)=\sqrt{-c^*}\). Thus the matrices \(\widehat T_i\) obtained from \eqref{eq:generators} with \(m=4\) and columns \eqref{eq:cols7} satisfy
\begin{equation}\label{eq:intertwine}
 U^\top H U=\operatorname{diag}(I_3,-1,I_4),\qquad
 T_1 U=U,\qquad T_{j_i}U=U\widehat T_i.
\end{equation}
It follows that
\[
 \widehat T_i=\operatorname{diag}(I_3,-1,I_4)\,U^\top H T_{j_i}U .
\]
For example, \(\widehat T_1\) is the restriction of \(T_{36}\). In this case
\[
 \widehat a_1=(1,r^2,0,r)^\top/\sqrt2,\qquad
 \widehat b_1=(1,-s^2,0,s)^\top/\sqrt2 .
\]
The matrix \(\widehat T_1\) fixes the third and seventh coordinate vectors. Its nontrivial block is
\[
\begin{aligned}
 &\widehat T_1[1,2,4,5,6,8]\\
 &\quad=\frac14
 \begin{pmatrix}
 1&-3r^2&3r&z&-zs^2&zs\\
 -3r^2&4-3r^4&3r^3&zr^2&-z&zr\\
 -3r&-3r^3&4+3r^2&zr&-zs&z\\
 -z&-zr^2&zr&1&3s^2&-3s\\
 zs^2&z&-zs&3s^2&4-3s^4&3s^3\\
 -zs&-zr&z&-3s&3s^3&4-3s^2
 \end{pmatrix}.
\end{aligned}
\]
Replacing \(q_1\) by \(q_2\) reverses the first coordinate in both columns, so \(\widehat T_2=F\widehat T_1 F\) where \(F=\operatorname{diag}(-1,1,1,1,-1,1,1,1)\).

All twelve matrices are given in \href{\matrices/H7.txt}{\texttt{H7.txt}} in the same repository as \href{\matrices/H9.txt}{\texttt{H9.txt}}. The \(i\)-th array in the former file is \(4\widehat T_i\). Equation~\eqref{eq:intertwine} and the index list in \eqref{eq:permutation} relate the two files.

\subsection{Quasi-isometry classes in dimension seven}\label{sec:manyseven}

\begin{proof}[Completion of the proof of Theorem~\ref{thm:seven}]
Fix \(F_1\) in \(P_4\) and take \(F=F_{36}\) and \(G=F_{108}\) in Section~\ref{sec:chain}. By \eqref{eq:permutation} they cut out the two opposite pentagons of \(F_1\) corresponding to \(q_1\) and \(q_{12}=-q_1\). Hence \(F\) and \(G\) are disjoint by flagness. They are not opposite facets of \(P_4\), since \(p_{36}+p_{108}=\obs e_1\).

Both marked facets meet \(F_1\) orthogonally. Thus at each step the two reflections in \eqref{eq:recur} fix \(a_1\) and \(b_1\), respectively. The reflection in \(\RR^{4,1}\) restricts on the supporting hyperplane of \(F_1\) to reflection in the corresponding pentagon. Hence the \(n\) copies of \(F_1\) form a single facet \(F^{(n)}\) of \(Q_{4,n}\) isometric to \(Q_{3,n}\), with normal pair \((a_1,b_1)\).

The restriction also respects both systems of vectors. Indeed let \(U_L,U_E\) be the two blocks of \(U\) in \eqref{eq:basis}. For a unit normal \(a=U_L\widehat a\) to the gluing facet and its second vector \(b=U_E\widehat b\), the reflection formulas give
\[
 R_a U_L=U_L R_{\widehat a},\qquad R_b U_E=U_E R_{\widehat b}.
\]
At the \(k\)-th stage, \(F^{(k)}\) meets the gluing facet in a pentagon. A third facet meets both precisely when it cuts out an edge of this pentagon, by flagness and simplicity. Thus the five pairs joined along its edges give exactly the identifications in the link. Together with \eqref{eq:intertwine}, the two reflection identities show by induction that the restricted matrices are obtained from \eqref{eq:cols7} by \eqref{eq:recur}.

Let \(\iota_n:\Gamma_{3,n}\to\Gamma_{4,n}\) be the isomorphism onto \(\Delta_{F^{(n)}}\) given by \eqref{eq:link}. The fixed space is \(M=U\HH^7\) for every \(n\). Each generator of \(\Delta_{F^{(n)}}\) fixes \(E_1\) pointwise since its plane is perpendicular to \(E_1\). Write \(\rho_{3,n}\) for the induced action on \(\HH^7\) via \(U\). On \(U\RR^{7,1}\oplus E_1\) we have, for every \(\gamma\in\Gamma_{3,n}\),
\begin{equation}\label{eq:all-restrictions}
 \rho_{4,n}(\iota_n\gamma)
 =\bigl(U\rho_{3,n}(\gamma)U^{-1}\bigr)\oplus I_{E_1},
\end{equation}
where \(U^{-1}\) is taken on the image of \(U\). Hence \(\rho_{3,n}\) is faithful.

Lemma~\ref{lem:slice} gives discreteness and convex cocompactness. If \(U_\infty\) is the boundary embedding induced by \(U\), the same lemma gives
\[
 U_\infty\bigl(\Lambda_{\HH^7}(\Gamma_{3,n})\bigr)
 =\Lambda_{\HH^9}(\Gamma_{4,n})\cap\partial_\infty M,
\]
and the left-hand side is homeomorphic to \(\mu^2\) by Section~\ref{sec:one-cell}. Indeed, the facet \(Q_{3,n}\) is compact, simple and right-angled. Its nerve is the link of \(F^{(n)}\) in the flag complex \(L(Q_{4,n})\), hence is a flag triangulation of \(\SSS^2\). Thus \eqref{eq:lp-growth} applies to \(X_{3,n}\).

For a compact right-angled polyhedron in \(\HH^3\) with flag nerve and \(m\) faces, simplicity and Euler's formula give \(2m-4\) vertices and \(3m-6\) edges. As in Example~17.4.3 of \cite{Davis}, the growth series of its reflection group \(W\) is given by \eqref{eq:growth} as
\begin{equation}\label{eq:threegrowth}
 A_W(z)=\frac{(1+z)^3}{(1-z)(1-(m-4)z+z^2)} .
\end{equation}
Each time we add a dodecahedron, we remove two pentagons and join five pairs of faces. Hence \(Q_{3,n}\) has \(12+5(n-1)=5n+7\) faces and
\[
 A_{W_{3,n}}(z)=\frac{(1+z)^3}{(1-z)(1-(5n+3)z+z^2)} .
\]
The smallest positive pole is the smaller root of the quadratic factor, which lies in \((0,1)\). By \eqref{eq:lp-growth},
\begin{equation}\label{eq:threshold7}
 \theta(X_{3,n})=1+\log_2\left(\frac{5n+3+\sqrt{(5n+3)^2-4}}{2}\right).
\end{equation}
This is strictly increasing in \(n\). Hence the groups \(\Gamma_{3,n}\) are pairwise non-quasi-isometric.
\end{proof}

The first three values for each family are given in Table~\ref{tab:thresholds}.
\begin{table}[htb]
\centering
\caption{Growth rates and critical exponents for top-dimensional \(\ell^p\)-homology. The last two columns are rounded.}\label{tab:thresholds}
\begin{tabular}{@{}ccccrr@{}}
\toprule
Ambient space & Limit set & \(n\) & Generators & \(\lambda(W_{d,n})\) & \(\theta(X_{d,n})\)\\
\midrule
\(\HH^9\)&\(\mu^3\)&1&120&112.76339&7.81715\\
& &2&226&218.74050&8.77308\\
& &3&332&324.73273&9.34311\\
\midrule
\(\HH^7\)&\(\mu^2\)&1&12&7.87298&3.97691\\
& &2&17&12.92262&4.69183\\
& &3&22&17.94427&5.16545\\
\bottomrule
\end{tabular}
\end{table}

For example, by \eqref{eq:threshold} and \eqref{eq:threshold7},
\[
 \theta(X_{4,1})<8<\theta(X_{4,2}),\qquad
 \theta(X_{3,1})<4<\theta(X_{3,2}).
\]
In top dimension there are no nonzero boundaries. Since \(\ell^r\subset\ell^p\) for \(1<r<p\), a nonzero top-dimensional \(\ell^r\)-cycle gives a nonzero \(\ell^p\)-homology class. Hence
\[
 \ell^8 H_4(X_{4,1})\ne0,\quad \ell^8 H_4(X_{4,2})=0,\qquad
 \ell^4 H_3(X_{3,1})\ne0,\quad \ell^4 H_3(X_{3,2})=0 .
\]

\begin{corollary}\label{cor:torsion-free}
Each of the two families represents infinitely many abstract commensurability classes. In \(\Isom(\HH^9)\) and \(\Isom(\HH^7)\) there are infinitely many pairwise non-quasi-isometric torsion-free convex cocompact groups with limit sets homeomorphic to \(\mu^3\) and \(\mu^2\), respectively.
\end{corollary}

\begin{proof}
Finite-index subgroups are quasi-isometric to the ambient group \cite{BH}, which gives the commensurability statement. For the torsion-free assertion, take the kernel of the natural homomorphism from \(\Gamma_{d,n}\) to the direct product of all its vertex groups. Every finite subgroup of \(\Gamma_{d,n}\) fixes a point in the \(\operatorname{CAT}(-1)\) building \(X_{d,n}\) and hence is conjugate into a clique subgroup, on which the homomorphism is injective. Thus the kernel is torsion-free of finite index, preserving convex cocompactness and the limit set.
\end{proof}

\subsection{A L\"obell polyhedron}\label{sec:lobell}
The twelve rotations associated to the dodecahedron were obtained by restriction from \(\HH^9\). We now construct fourteen rotations directly in \(\HH^7\). The polyhedron we use is the L\"obell polyhedron with two hexagons and twelve pentagons.

Let \(u(\theta)=(\cos\theta,\sin\theta)\) and choose \(t>0\) such that
\[
 \cosh(2t)=\sqrt3,\qquad \sinh(2t)=\sqrt2 .
\]
In \(\RR^{3,1}\), with the last coordinate timelike, take the following fourteen vectors, where \(j\) is taken modulo six:
\begin{equation}\label{eq:lobell}
\begin{aligned}
 c_\pm&=(0,0,\pm\cosh t,\sinh t),\\
 a_j&=(\sqrt2\,u(j\pi/3),\sinh t,\cosh t),\\
 d_j&=(\sqrt2\,u(j\pi/3+\pi/6),-\sinh t,\cosh t).
\end{aligned}
\end{equation}
These are unit spacelike vectors. Denote by \(D\) the intersection of their closed negative half-spaces in \(\HH^3\). We use the same letters for the vectors and the corresponding faces.

\begin{lemma}\label{lem:lobell}
The polyhedron \(D\) is compact and right-angled. The two faces \(c_+,c_-\) are disjoint hexagons. The remaining faces are pentagons. The least distance between supporting planes of disjoint faces is \(\operatorname{arcosh}\sqrt2\).
\end{lemma}

\begin{proof}
The point \(e_4\) is interior to \(D\). We have
\[
 \pv{c_+}{c_-}=-\sqrt3,\qquad
 \pv{c_+}{a_j}=\pv{c_-}{d_j}=0,\qquad
 \pv{c_+}{d_j}=\pv{c_-}{a_j}=-\sqrt2 .
\]
For the other pairs we get
\begin{align*}
 \pv{a_i}{a_j}=\pv{d_i}{d_j}&=2\cos((i-j)\pi/3)-1,\\
 \pv{a_i}{d_j}&=2\cos((i-j)\pi/3-\pi/6)-\sqrt3 .
\end{align*}
Thus \(a_i\) is perpendicular to \(c_+,a_{i-1},a_{i+1},d_{i-1},d_i\). Up to cyclic change of the indices, the triples of mutually orthogonal vectors are
\begin{equation}\label{eq:lobellvertices}
 (c_+,a_i,a_{i+1}),\quad (c_-,d_i,d_{i+1}),\quad
 (a_i,a_{i+1},d_i),\quad (d_{i-1},d_i,a_i).
\end{equation}

First we check that no ideal points occur. In the Klein chart write a point as \((p,z,1)\), where \(p\in\RR^2\). The inequalities for \(c_\pm\) give \(|z|\le\tanh t\). For \(p\ne0\) and \(z\ge0\) choose a direction \(u(j\pi/3)\) making angle at most \(\pi/6\) with \(p\), and use the inequality for \(a_j\). For \(z<0\) use the closest direction in the other family and the corresponding inequality for \(d_j\). Thus \(\sqrt{3/2}\,\|p\|\le\cosh t-|z|\sinh t\), also true for \(p=0\). We obtain
\[
 \|p\|^2+z^2\le B(|z|),\qquad
 B(s)=s^2+\tfrac23(\cosh t-s\sinh t)^2 .
\]
The function \(B\) is convex on \([0,\tanh t]\), and
\[
 B(0)=\frac{1+\sqrt3}{3}<1,\qquad
 B(\tanh t)=1-\frac1{3\cosh^2 t}<1 .
\]
Thus the intersection of the fourteen affine half-spaces is compact and contained in the open ball.

Every nonzero off-diagonal inner product belongs to
\[
 \{-\sqrt2,-\sqrt3,-2,-3,-2\sqrt3\}.
\]
The corresponding planes are disjoint. For each triple in \eqref{eq:lobellvertices}, project \(e_4\) to the orthogonal complement of the three normals as in Section~\ref{sec:one-cell}. This gives a vertex at which all other inequalities are strict. Conversely any vertex must lie on three mutually perpendicular planes. There are exactly \(24\) such triples, and each of the fourteen normals occurs in one of them. Hence all fourteen inequalities give faces, and precisely three faces meet at each vertex. Each \(c_\pm\) occurs six times and each \(a_i,d_i\) five times. The distance assertion follows from the list of inner products.
\end{proof}

As in Section~\ref{sec:chain}, form a chain \(D_n\) of \(n\) copies of \(D\) using the two hexagons in the order \(c_-,c_+\). Thus \(c_+\) remains free in the first copy. Put \(\Pi_n=G(L(D_n))\).

\begin{proposition}\label{prop:lobell}
For every \(n\ge1\), the group \(\Pi_n\) admits a discrete, faithful, convex cocompact representation in \(\Isom(\HH^7)\) with limit set homeomorphic to \(\mu^2\). The groups \(\Pi_n\) are pairwise non-quasi-isometric. If \(n\not\equiv4\pmod5\), then \(\Pi_n\) is not quasi-isometric to any of the groups \(\Gamma_{3,k}\) in Theorem~\ref{thm:seven}.
\end{proposition}

\begin{proof}
Write \(\RR^{7,1}=\RR^{3,1}\oplus\RR^4\), and let \(f_0,f_1,f_2,f_3\) be an orthonormal basis of \(\RR^4\). For the first vector of each pair take the outward normal in \eqref{eq:lobell}. For the second vector use the following table:
\[
\begin{array}{c|cccc}
 \text{Face}&c_+&c_-&a_j&d_j\\ \hline
 \text{Second vector}&f_3&f_3&f_{j\bmod 3}&f_{(j+2)\bmod 3}
\end{array}
\]
For example, the three faces \(a_0,a_1,d_0\) have second vectors \(f_0,f_1,f_2\). In either of the last two triples of \eqref{eq:lobellvertices} the subscripts of the second vectors are \(i,i+1,i+2\) modulo three in some order. In the first two triples the subscripts are \(3\) and two consecutive residues. Thus adjacent faces have orthogonal rotation planes.

For disjoint faces the largest inner product of the first vectors is \(-\sqrt2\). It occurs only for a hexagon and a pentagon, in which case the two second vectors are orthogonal. Thus the corresponding bisector inner products are \(-3\sqrt2/4<-1\). In all other cases they are at most
\[
 -\tfrac34\sqrt3+\tfrac14<-1 .
\]
Taking \(o=(e_4,0)\), we can apply the \KeyLemma{}.

For \(D_n\) we apply \eqref{eq:recur} at each hexagon. The second vector of a gluing face is now \(\pm f_3\), so every second vector of a pentagon is unchanged. The two faces which join at any edge of the gluing hexagon have the same first vector by perpendicularity and the same second vector by this reflection rule. The convexity and distance arguments of Lemma~\ref{lem:glue} apply with \(\delta_0=\operatorname{arcosh}\sqrt2\). In particular the chamber is compact, simple and right-angled. The projection argument of Section~\ref{sec:one-cell} gives a flag nerve. For a new pair of supporting planes separated by the gluing plane, the first inner product is at most \(-\cosh(2\delta_0)=-3\). The bisector inner products are therefore at most \(-9/4+1/4=-2\). For pairs in the same piece both Gram entries are preserved. Here no Galois relation between the two Gram matrices is needed.

The original point \(o\) is still interior to the chamber. The two end generators generate \(C_3*C_3\). The \KeyLemma{} gives the required representation. By Section~\ref{sec:one-cell} its limit set is homeomorphic to \(\mu^2\). The nerve of \(D_n\) is a flag triangulation of \(\SSS^2\), and three chambers meet at each panel of the building. Thus \eqref{eq:lp-growth} applies to this family as well.

Each gluing removes two hexagons and joins six pairs of faces. Hence \(D_n\) has \(14+6(n-1)=6n+8\) faces. By \eqref{eq:threegrowth}, the growth rate \(\lambda_n>1\) of its reflection group satisfies
\[
 \lambda_n+\lambda_n^{-1}=6n+4 .
\]
It follows that \(\lambda_n\) is strictly increasing in \(n\). By \eqref{eq:lp-growth} the groups \(\Pi_n\) are pairwise non-quasi-isometric. If \(\Pi_n\) is quasi-isometric to \(\Gamma_{3,k}\), the two growth rates must agree. Hence \(6n+4=5k+3\), which implies \(n\equiv4\pmod5\).
\end{proof}

For example, \(D_4\) and \(Q_{3,5}\) both have \(32\) faces. Thus the critical exponent in \eqref{eq:lp-growth} does not distinguish \(\Pi_4\) from \(\Gamma_{3,5}\).

\subsection{Adjoint traces in dimension seven}\label{sec:trace-seven}
The two families of representations in \(\HH^7\) have different adjoint trace fields. This calculation does not decide whether \(\Pi_4\) and \(\Gamma_{3,5}\) are quasi-isometric.

\begin{proposition}\label{prop:trace-seven}
For every \(n\ge1\), the ordinary and adjoint trace rings of \(\rho_{3,n}(\Gamma_{3,n})\) are both \(\ZZ[1/2]\). In particular the adjoint trace field is \(\QQ\). No finite-index subgroup of this image is conjugate into an arithmetic lattice in \(\Isom(\HH^7)\).
\end{proposition}

\begin{proof}
Let \(A=\rho_{3,n}(\gamma)\) and \(\widetilde A=\rho_{4,n}(\iota_n\gamma)\). By \eqref{eq:all-restrictions}, \(\tr(\widetilde A^j)=\tr(A^j)+2\) for every \(j\ge1\). To compare the adjoint traces, write \(\Ad_N\) for the adjoint representation of \(\Isom(\HH^N)\). Applying \eqref{eq:adtrace} in the two dimensions gives
\begin{equation}\label{eq:ad-restriction}
 \tr(\Ad_9\widetilde A)
 =\tr(\Ad_7 A)+2\tr A+1 .
\end{equation}
Consequently Proposition~\ref{prop:trace} gives \(\tr A,\tr(\Ad_7 A)\in\ZZ[1/2]\).

Take \(A=\widehat T_2\widehat T_{10}\). We glue first along face \(1\) and thereafter at the far end, so faces \(2\) and \(10\) retain their vectors for all \(n\). By \eqref{eq:permutation} and \eqref{eq:intertwine} we have \(\widetilde A=T_{60}T_{106}\). Hence, by the calculation in Proposition~\ref{prop:trace},
\[
 \tr A=\frac{41}4,\qquad
 \tr(A^2)=\frac{641}{16},\qquad
 \tr(A^4)=\frac{371777}{256}.
\]
Applying \eqref{eq:ad-restriction} to \(A\) and \(A^2\) yields
\[
 \tr(\Ad_7 A)=54-2\cdot\frac{41}4-1=\frac{65}2,\qquad
 \tr(\Ad_7(A^2))=\frac{315}2-2\cdot\frac{641}{16}-1=\frac{611}8 .
\]
Since \(41/4-10=1/4\) and \(65/2-32=1/2\), both rings contain \(1/2\). The nonintegral trace \(65/2\) gives the last assertion by Lemma~\ref{lem:integral}.
\end{proof}

\begin{proposition}\label{prop:lobell-trace}
For the representation of \(\Pi_n\) in Proposition~\ref{prop:lobell}, the adjoint trace field is \(\QQ(\sqrt3)\). No finite-index subgroup of its image is conjugate into an arithmetic lattice in \(\Isom(\HH^7)\).
\end{proposition}

\begin{proof}
We use the notation of Section~\ref{sec:trace-nine}. Write \(K=\QQ(\sqrt3)\). Give the two hexagons type \(0\) and the pentagons type \(1\). Retain the types under reflection and when two pentagons join. With \(\tau_i\) the type of a face, the calculation in Lemma~\ref{lem:lobell} gives
\[
 g_{ij}\in(\sqrt2)^{\tau_i+\tau_j}K .
\]
As in Lemma~\ref{lem:glue}, keep the vectors of all copies during the induction. When we reflect in face \(l\), an old and a new vector have product \(g_{ij}-2g_{il}g_{lj}\). Both terms belong to \((\sqrt2)^{\tau_i+\tau_j}K\) since \(2^{\tau_l}\in K\). Products of two reflected vectors are unchanged. In the second system we reflect only in the direction \(f_3\). Thus \(b_{ij}\in\{0,\pm1\}\) and \(b_{ij}=0\) for different types. Consequently \(D_{ij}\) has entries in \(K\) for faces of the same type and in \(\sqrt2 K\) otherwise. A cyclic sequence changes type an even number of times. Since \(B\) has entries in \(K\), every trace in \eqref{eq:traceword} lies in \(K\). Equation~\eqref{eq:adtrace} gives the same conclusion for the adjoint traces.

The free hexagon \(c_+\) and all twelve original pentagons retain their vector pairs under gluing, including the pentagons which join other faces. Writing \(T_a\) for the rotation with first vector \(a\), we obtain from \eqref{eq:pairpoly}:
\[
\begin{array}{c|cc|cc|c}
 A&g&b&t&u&\tr(\Ad A)\\ \hline
 T_{a_2}T_{d_0}&-\sqrt3&1&7+3\sqrt3/2&12+3\sqrt3&46+9\sqrt3\\
 T_{c_+}T_{d_0}&-\sqrt2&0&5/2&-6&10
\end{array}
\]
Indeed, \eqref{eq:pairpoly} gives \(\tr(\Ad A)=6+4t+u\) in dimension seven. The adjoint trace in the first row generates \(K\) over \(\QQ\). In the second row the same formula for \(A^2\) gives
\[
 \tr(\Ad(A^2))=6+4(t^2-2u)+u^2-2t^2+2=209/2 .
\]
This rational number is not an integer, so Lemma~\ref{lem:integral} again applies.
\end{proof}

\section{Remarks on dimensions eight and six}\label{sec:remarks}
By the van Kampen--Flores theorem and Theorems~\ref{thm:nine} and~\ref{thm:seven}, the least real hyperbolic dimension for a convex cocompact group with limit set homeomorphic to \(\mu^3\) or \(\mu^2\) lies in
\[
 \{8,9\}\quad\text{for }\mu^3,\qquad \{6,7\}\quad\text{for }\mu^2.
\]
We now show that our ambient dimensions \(9\) and \(7\) are sharp for the groups \(\Gamma_{d,n}\).

\begin{proposition}\label{prop:sharp}
For \(d\in\{3,4\}\) and every \(n\ge1\), the least dimension of a real hyperbolic space admitting a discrete faithful action of \(\Gamma_{d,n}\) is \(2d+1\).
\end{proposition}

We begin with three auxiliary results.

\begin{lemma}\label{lem:restrict}
Suppose a discrete subgroup of \(\Isom(\HH^N)\) centralizes a finite subgroup \(A\). Then its restriction to \(\Fix(A)\) has discrete image and finite kernel. In particular, the restriction is faithful on any subgroup having no nontrivial finite normal subgroup.
\end{lemma}

\begin{proof}
The finite subgroup \(A\) fixes a point in \(\HH^N\), so its linear fixed space in \(\RR^{N,1}\) is Lorentzian and its orthogonal complement is positive definite. The centralizer preserves this orthogonal decomposition. Because the orthogonal group of the positive definite summand is compact, the kernel of restriction intersects the discrete group in a finite subgroup, and any sequence of distinct restricted elements converging to the identity would have lifts accumulating in the product, contradicting discreteness. Faithfulness follows from normality of the kernel.
\end{proof}

\begin{lemma}\label{lem:finite-core}
A graph product of nontrivial finite groups over a finite graph has no nontrivial finite normal subgroup if each vertex has a nonneighbor.
\end{lemma}

\begin{proof}
First, every finite subgroup of a graph product over a finite graph is conjugate into a clique subgroup. This is clear for a complete graph. Otherwise choose a vertex \(i\) having a nonneighbor. Writing \(G_S\) for the subgroup on the vertex set \(S\), the presentation gives
\[
 G=G_{V\setminus\{i\}}*_{G_{\Lk(i)}}G_{\{i\}\cup\Lk(i)} .
\]
A finite subgroup fixes a vertex of the Bass--Serre tree. Both factors have fewer vertices, so induction proves the assertion.

A nontrivial finite normal subgroup would therefore contain a nontrivial element of a clique subgroup, with a nontrivial coordinate at some vertex \(i\). Choosing a nonneighbor \(j\) of \(i\) and retracting onto the full subgraph \(\{i,j\}\) maps the finite normal subgroup to a nontrivial finite normal subgroup of the free product of the two vertex groups. However, any finite normal subgroup of a free product of two nontrivial finite groups fixes a point of its Bass--Serre tree and hence fixes the entire minimal tree by normality, contradicting triviality of edge stabilizers.
\end{proof}

\begin{proposition}\label{prop:pentagon}
Let \(K\) be the graph product of five finite groups of order at least three over a pentagon. Then \(K\) admits no discrete faithful representation in \(\Isom(\HH^4)\).
\end{proposition}

\begin{proof}
Suppose for contradiction that such a representation exists. For each vertex group \(A_i\), let \(E_i\subset\RR^{4,1}\) be the orthogonal complement of its linear fixed space. Then \(E_i\) is positive definite of dimension at least two, since \(A_i\) acts faithfully on it. The centralizer of \(A_i\) in \(K\) contains the free product of its two neighboring vertex groups, which is not virtually cyclic. If \(\dim E_i\ge3\), then \(\dim\Fix(A_i)\le 1\), and Lemma~\ref{lem:restrict} would give a finite kernel and a discrete image on a point or a line. Such an image is virtually cyclic. This is impossible, since the inverse image of a cyclic subgroup of finite index is generated by the finite kernel and one lift, so that the lift generates a subgroup of finite index. Thus each \(E_i\) is a positive plane.

For adjacent \(i,j\) the orthogonal projections onto \(E_i\) and \(E_j\) commute. Indeed the complementary projections are obtained by averaging over the two commuting finite groups. In particular each group preserves the intersection \(E_i\cap E_j\).

If this intersection is a line, each group acts by signs on that line and on the perpendicular line in its own plane. Having order at least three, each must be the full group of four sign changes. Both then contain the reflection which changes the sign on the common line alone. This contradicts faithfulness on \(A_i\times A_j\).

Suppose that \(E_i=E_j\). If \(A_i\) contains a reflection, \(A_j\) preserves its two eigenlines and so is the full group of sign changes. It would contain the same reflection. Similarly \(A_j\) cannot contain a reflection. Hence both are rotation groups. Each contains a rotation of order greater than two, so its centralizer preserves the plane and acts there by rotations. Conversely any isometry preserving this plane and acting on it by rotations centralizes both groups. Thus the two centralizers are equal. But the other neighbor of \(i\) commutes with \(A_i\) and generates a free product with \(A_j\). This is impossible.

The commuting projections and the trivial intersection now give \(E_i\perp E_j\).
Indexing modulo \(5\), the planes \(E_{i-1}\) and \(E_{i+1}\) both lie in the three-dimensional space \(E_i^\perp\). Choose a positive line \(\ell_i\subset E_{i-1}\cap E_{i+1}\). For \(i\ne j\), up to reversing the cyclic order, \(j=i+1\) or \(i+2\). In the first case \(\ell_i\subset E_{i+1}\) and \(\ell_j\subset E_i\). In the second case \(\ell_i\subset E_{i-1}\) and \(\ell_j\subset E_{i+3}\), again adjacent planes modulo five. Thus \(\ell_i\perp\ell_j\). This produces five mutually orthogonal positive lines in \(\RR^{4,1}\), a contradiction.
\end{proof}

\begin{proof}[Proof of Proposition~\ref{prop:sharp}]
At the free end of the first copy of \(P_d\) in \(Q_{d,n}\), choose a pentagonal two-face. For \(d=3\) take the end facet itself, and for \(d=4\) take any pentagonal face of the end dodecahedron. This pentagon is unaffected by subsequent gluings. Its \(d-2\) containing facets form a clique. The link of this clique is the nerve of the five edges of the pentagon, hence a five-cycle. By flagness it is a full subcomplex of \(L(Q_{d,n})\), so there are no additional commutation relations among the five corresponding generators. Thus a subgroup \(A\cong(C_3)^{d-2}\) centralizes a copy of the pentagon group \(K\).

Suppose that \(\Gamma_{d,n}\) acts discretely and faithfully on \(\HH^{2d}\). At a point fixed by \(A\), the tangent representation is faithful, since an isometry fixing a point is determined by its derivative there. Each conjugate pair of nontrivial characters requires two real tangent directions. Faithfulness requires at least \(d-2\) characters independent over \(\mathbb F_3\), choosing one from each conjugate pair. Hence
\[
 \dim\Fix(A)\le 2d-2(d-2)=4 .
\]
Lemmas~\ref{lem:restrict} and~\ref{lem:finite-core} give a discrete faithful action of \(K\) on this fixed point set. Extending by the identity on an orthogonal complement if necessary, we obtain such an action on \(\HH^4\), contradicting Proposition~\ref{prop:pentagon}. The same extension excludes every smaller ambient dimension. The upper bounds follow from Theorems~\ref{thm:nine} and~\ref{thm:seven}.
\end{proof}

\begin{corollary}
Suppose that \(\rho:\Gamma_{4,1}\to\Isom(\HH^9)\) is discrete, faithful and convex cocompact. For each facet \(F\) the space \(M=\Fix(\rho(s_F))\) has dimension seven. The restricted action of \(\Delta_F\) on \(M\) is discrete, faithful and convex cocompact, and
\[
 \Lambda_M(\Delta_F)=\Lambda_{\HH^9}(\rho(\Gamma_{4,1}))\cap\partial_\infty M\cong\mu^2 .
\]
\end{corollary}

\begin{proof}
Each order-three generator moves at least two real directions, so \(\dim\Fix(\rho(s_F))\le 7\). Every face of the dodecahedron has an opposite face. Thus by Lemmas~\ref{lem:slice} and~\ref{lem:finite-core}, the link subgroup \(\Delta_F\cong\Gamma_{3,1}\) restricts to a discrete, faithful, convex cocompact action on \(\Fix(\rho(s_F))\). Proposition~\ref{prop:sharp} forces \(\dim\Fix(\rho(s_F))\ge 7\), and the boundary identification follows as in the proof of Theorem~\ref{thm:seven}.
\end{proof}

The spectral formula \eqref{eq:spectral} also holds for every representation in this corollary. Each generator moves a positive plane. Two commuting generators cannot have the same moving plane, since \(C_3\times C_3\) cannot act faithfully by rotations of one plane. A line of intersection would be invariant under a rotation of order three in its plane, which is impossible. The orthogonal projections commute, as in Proposition~\ref{prop:pentagon}, so the four moving planes at a vertex are pairwise orthogonal.

\begin{remark}
The least dimension for the group \(\Pi_n\) of Section~\ref{sec:lobell} is also seven. Indeed each \(a_i\) meets \(c_+\) and is disjoint from \(c_-\), so it remains a pentagon after all the gluings. Its generator centralizes the pentagon group in Proposition~\ref{prop:pentagon}, and the proof of Proposition~\ref{prop:sharp} applies.
\end{remark}

\begin{remark}
In Question~1.3 of \cite{Ma} the first author asked about the groups \(G_q\) obtained from the dodecahedron by replacing \(C_3\) by \(C_q\) for \(q\ge4\). The same pentagon argument rules out a discrete faithful action of \(G_q\) on \(\HH^6\). Indeed a faithful action of one vertex group moves at least two tangent directions. By Lemmas~\ref{lem:restrict} and~\ref{lem:finite-core} its five neighbors would give a discrete faithful pentagon group on a fixed space of dimension at most four, contrary to Proposition~\ref{prop:pentagon}.

What happens in \(\HH^7\) if we keep the planes of Section~\ref{sec:explicit-seven} and simply change the angle to \(-2\pi/q\)? For the base point \(o\) at the center of the dodecahedron in \(\HH^3\subset\HH^7\), a calculation as in the \KeyLemma{} gives the two unit bisector normals
\[
 m_i^\pm(q)=\sin(\pi/q)v_i\pm\cos(\pi/q)w_i .
\]
Take the pair of faces \(2,10\) used in the proof of Proposition~\ref{prop:trace-seven}. We have
\[
 \pv{m_2^+(q)}{m_{10}^+(q)}
 =-\obs\sin^2(\pi/q)+(\obs-1)\cos^2(\pi/q)
 \in[-1/2,\obs-1).
\]
Thus the two bisecting hyperplanes intersect already for \(q=4\), and they intersect for every larger \(q\). This calculation only shows that the separation condition fails for these planes and this base point. It does not decide discreteness.
\end{remark}

\section*{AI disclosure}
All mathematical ideas, constructions and proofs in this paper are due to the authors. OpenAI models were used to assist with verification calculations, and Google Gemini was used for language polishing. The authors take full responsibility for the accuracy and integrity of the paper.


\begin{thebibliography}{99}

\bibitem{Bourdon}
M.~Bourdon, \href{https://doi.org/10.1016/S0764-4442(97)88712-5}{\emph{Sur la dimension de Hausdorff de l'ensemble limite d'une famille de sous-groupes convexes co-compacts}}, C. R. Acad. Sci. Paris S\'er. I Math. \textbf{325} (1997), no.~10, 1097--1100.

\bibitem{BourdonGAFA}
M.~Bourdon, \href{https://doi.org/10.1007/PL00001619}{\emph{Immeubles hyperboliques, dimension conforme et rigidit\'e de Mostow}}, Geom. Funct. Anal. \textbf{7} (1997), 245--268.

\bibitem{Bourdon16}
M.~Bourdon, \href{https://doi.org/10.5802/aif.3030}{\emph{Cohomologie \(\ell_p\) en degr\'es sup\'erieurs et dimension conforme}}, Ann. Inst. Fourier (Grenoble) \textbf{66} (2016), no.~3, 1013--1043.

\bibitem{BP99}
M.~Bourdon and H.~Pajot, \href{https://doi.org/10.1090/S0002-9939-99-04901-1}{\emph{Poincar\'e inequalities and quasiconformal structure on the boundary of some hyperbolic buildings}}, Proc. Amer. Math. Soc. \textbf{127} (1999), no.~8, 2315--2324.

\bibitem{BP03}
M.~Bourdon and H.~Pajot, \href{https://doi.org/10.1515/crll.2003.043}{\emph{Cohomologie \(\ell_p\) et espaces de Besov}}, J. Reine Angew. Math. \textbf{558} (2003), 85--108.

\bibitem{BH}
M.~R. Bridson and A.~Haefliger, \href{https://doi.org/10.1007/978-3-662-12494-9}{\emph{Metric spaces of non-positive curvature}}, Grundlehren Math. Wiss. \textbf{319}, Springer, Berlin, 1999.

\bibitem{CDSS}
C.~H. Cashen, P.~Dani, K.~Schreve, and E.~Stark, \href{https://doi.org/10.1093/imrn/rnag144}{\emph{Conformal dimension bounds, Pontryagin sphere boundaries, and algebraic fibering of right-angled Coxeter groups}}, Int. Math. Res. Not. IMRN \textbf{2026}, no.~14, Paper No.~rnag144.

\bibitem{Clais}
A.~Clais, \href{https://doi.org/10.1016/j.crma.2017.06.006}{\emph{Conformal dimension on boundary of right-angled hyperbolic buildings}}, C. R. Math. Acad. Sci. Paris \textbf{355} (2017), no.~7, 819--823.

\bibitem{Coxeter}
H.~S.~M. Coxeter, \emph{Regular polytopes}, third edition, Dover, New York, 1973.

\bibitem{Davis}
M.~W. Davis, \href{https://doi.org/10.1007/978-3-031-91303-7}{\emph{The geometry and topology of Coxeter groups}}, second edition, Springer Monographs in Mathematics, Springer, Cham, 2025.

\bibitem{DLMR}
S.~Douba, G.-S.~Lee, L.~Marquis, and L.~Ruffoni, \href{https://doi.org/10.1112/blms.70319}{\emph{Convex cocompact groups in real hyperbolic spaces with limit set a Pontryagin sphere}}, Bull. Lond. Math. Soc. \textbf{58} (2026), no.~4, Paper No.~e70319.

\bibitem{DLMR3}
S.~Douba, G.-S.~Lee, L.~Marquis, and L.~Ruffoni, \emph{Convex cocompact groups with three-dimensional limit sets}, \href{https://arxiv.org/abs/2604.00466}{arXiv:2604.00466}, 2026.

\bibitem{DO}
J.~Dymara and D.~Osajda, \href{https://doi.org/10.4064/fm197-0-6}{\emph{Boundaries of right-angled hyperbolic buildings}}, Fund. Math. \textbf{197} (2007), 123--165.

\bibitem{Green}
E.~R. Green, \href{https://etheses.whiterose.ac.uk/id/eprint/236/}{\emph{Graph products of groups}}, Ph.D. thesis, University of Leeds, 1990.

\bibitem{KK}
M.~Kapovich and B.~Kleiner, \href{https://doi.org/10.1016/S0012-9593(00)01049-1}{\emph{Hyperbolic groups with low-dimensional boundary}}, Ann. Sci. \'Ecole Norm. Sup. (4) \textbf{33} (2000), no.~5, 647--669.

\bibitem{LN}
A.~L\'opez Neumann, \href{https://doi.org/10.1007/s10711-024-00930-2}{\emph{Top degree \(\ell^p\)-homology and conformal dimension of buildings}}, Geom. Dedicata \textbf{218} (2024), Paper No.~83.

\bibitem{Ma}
J.~Ma, \href{https://doi.org/10.1093/imrn/rnag026}{\emph{The universal 2D Menger space as limit sets of higher-dimensional Kleinian groups}}, Int. Math. Res. Not. IMRN \textbf{2026}, no.~4, Paper No.~rnag026.

\bibitem{MYZ}
J.~Ma, J.~Yoon, and F.~Zheng, \emph{Discrete embeddings of hyperbolic groups with Pontryagin-surface boundaries}, \href{https://arxiv.org/abs/2608.18163}{arXiv:2608.18163}, 2026.

\bibitem{MZ}
J.~Ma and F.~Zheng, \href{https://doi.org/10.1090/mcom/3625}{\emph{Orientable hyperbolic 4-manifolds over the 120-cell}}, Math. Comp. \textbf{90} (2021), no.~331, 2463--2501.

\bibitem{Matousek}
J.~Matou\v{s}ek, \emph{Using the Borsuk--Ulam theorem. Lectures on topological methods in combinatorics and geometry}, second corrected printing, Universitext, Springer, Berlin, 2008.

\bibitem{Morris}
D.~W. Morris, \href{https://deductivepress.ca/dmorris/books/IntroArithGrps/IntroArithGrps-FINAL.pdf}{\emph{Introduction to arithmetic groups}}, Deductive Press, 2015.

\bibitem{Pansu}
P.~Pansu, \href{https://doi.org/10.5186/aasfm.1989.1424}{\emph{Dimension conforme et sph\`ere \`a l'infini des vari\'et\'es \`a courbure n\'egative}}, Ann. Acad. Sci. Fenn. Ser. A I Math. \textbf{14} (1989), 177--212.

\bibitem{Xie}
X.~Xie, \href{https://doi.org/10.1016/j.top.2005.06.005}{\emph{Quasi-isometric rigidity of Fuchsian buildings}}, Topology \textbf{45} (2006), no.~1, 101--169.

\end{thebibliography}
\end{document}